\documentclass[ASNA]{USG}

\newcommand{\sgn}{\operatorname{sgn}}
\newcommand{\SGN}{\operatorname{SGN}}
\newcommand{\dist}{\operatorname{dist}}
\newcommand{\R}{\mathbb{R}}
\newcommand{\Z}{\mathbb{Z}}
\newcommand{\D}{\mathcal{D}}
\newcommand{\K}{\mathcal{K}}
\newcommand{\hred}{\bar{h}}% reduced map (\hb is already used by the class)

\ifdefined\HIGHLIGHT
  \newenvironment{newtext}{\color{blue}}{}
\else
  \newenvironment{newtext}{}{}
\fi

\makeatletter
\def\@@articletype{\rule[-4\p@]{4\p@}{15\p@}\hskip0\p@
  {\arttypefont\bf\uppercase{\letterspace to 1.15\naturalwidth{\@articletype}}}}
\makeatother

\makeatletter
\patchcmd{\@maketitle}{\includegraphics[width=26.5mm]{Wiley_logo.eps}}{}{}{\ClassWarning{USG}{logo patch failed}}
\makeatother

\graphicspath{{./}}

\articletype{RESEARCH ARTICLE}
\journal{Preprint submitted to arXiv.org}
\volume{0}
\copyyear{2026}
\startpage{1}
\articledoi{10.48550/arXiv.2612.XXXXX}

\begin{document}

\title{Dither-Free Multivariable Extremum Seeking Control via Sliding Mode and Cyclic Search}

\author[1]{Nerito Oliveira Aminde}
\author[2]{Tiago Roux Oliveira}
\author[2]{Victor Hugo Pereira Rodrigues}
\author[3]{Liu Hsu}

\authormark{AMINDE \textsc{et al.}}
\titlemark{Dither-Free Multivariable Extremum Seeking Control via Sliding Mode and Cyclic Search}

\address[1]{\orgdiv{Department of Electrical Engineering, }\orgname{Federal Center for Technological Education ``Celso Suckow da Fonseca'' (CEFET/RJ), }%
\orgaddress{\city{Angra dos Reis, }\state{RJ, }\postcode{23953-030, }\country{Brazil}}}

\address[2]{\orgdiv{Department of Electronics and Telecommunication Engineering, }\orgname{State University of Rio de Janeiro (UERJ), }%
\orgaddress{\city{Rio de Janeiro, }\state{RJ, }\postcode{20550-900, }\country{Brazil}}}

\address[3]{\orgdiv{Program of Electrical Engineering, }\orgname{Federal University of Rio de Janeiro (COPPE/UFRJ), }%
\orgaddress{\city{Rio de Janeiro, }\state{RJ, }\postcode{21941-972, }\country{Brazil}}%
\def\authorsep{}}% <- suppresses the stray ``|'' that USG.cls prints after the last affiliation unless there are exactly four

\corres{Tiago Roux Oliveira (\email{tiagoroux@uerj.br})}

\fundingInfo{CAPES, CNPq, and FAPERJ.}


\abstract[ABSTRACT]{We introduce a multivariable extremum seeking controller that dispenses
with dither signals, gradient estimates, and averaging. The algorithm
combines a sliding mode with a periodic switching function, which resolves
the unknown and sign-changing control direction, with a cyclic search that
visits one input direction at a time, and it employs an integral sliding
variable that keeps the search alive even when the reference is saturated. 
For static maps, we prove, through a cycle-by-cycle analysis, finite-time entrance into an arbitrarily small neighborhood of the maximizer and establish an explicit ultimate bound on the optimality gap. We require only that the maximizer
be the unique stationary point and that the gradient be bounded from below
away from it; the map may have multiple extrema along the search
directions. Using time scaling, we extend the design to stable linear
dynamics of unknown order and relative degree, and establish practical
sliding and an explicit ultimate bound. Simulations, including a
Rosenbrock-type map, illustrate the results.}

\maketitle

%=============================================================================
\section{Introduction}
%=============================================================================

Extremum seeking control (ESC) is a model-free real-time optimization method:
a feedback law drives the input of an uncertain system towards the optimizer
of an unknown, possibly time-varying, objective function using only
measurements of the objective \cite{AK:03,NMMM:10}. Since its origin in the
1920s, ESC has been applied to automotive systems, robotics, process control,
neuromuscular stimulation, games, wind farms, bioreactors and traffic
networks
\cite{NMMM:10,OK:22,POPF2020,ORKBEK:19,Basar_heat,Basar_heterogeneous,SO:21,RPFT:19,OFKK2020,YSOK:2020}.
Recent overviews of the field at the start of its second century are given in
\cite{OPG:26,OKB:26}. Many of these problems have several decision variables, which motivates
multivariable ESC (MESC) schemes
\cite{AK:03,GKN:12,XLS:14,TM:17,PODM:20}.

The most widespread MESC algorithms are perturbation-based gradient and
Newton schemes \cite{GKN:12}. They estimate the gradient (and, for Newton
schemes, the Hessian) through small periodic dithers, and their analysis
relies on averaging and singular perturbations. This yields local
\cite{GKN:12} or semi-global practical \cite{TNM:06} stability, and the
admissible adaptation speed is limited by the time-scale separation between
dither, plant and estimator. Extensions to delays and partial differential
equations are available
\cite{OKT:17,OK:22,OK:23,Emilia_TAC,Damir_LCSS,Newton_TDS,Damir_EJC,PDE_cascades_SCL,RAD_PDE_ALCOS},
as are event-triggered implementations \cite{RODK:25} and gradient- and
Newton-based schemes with unit-vector control laws \cite{LROK:26}. Other
directions include bounded extremum seeking, with update rates that are
bounded independently of the objective and applications to source seeking
with nonholonomic vehicles \cite{S:17}, distributed extremum seeking for
constrained optimization in multi-agent systems \cite{QCGSD:25}, and
data-driven schemes that replace the dither-based gradient estimate by a
set-based estimator for nonconvex costs with bounded curvature and known
steady-state gain \cite{KPCD:24}.
These trade-offs are inherent to the dither-based approach, not defects:
averaging-based designs provide gradient information under mild assumptions,
while the alternative pursued here exchanges that information for a
tracking problem with an unknown and sign-changing control direction.

Sliding-mode control is a natural tool for uncertain systems
\cite{OFH:23}: it provides exact output tracking under output feedback
for uncertain multivariable plants \cite{NPOH:14}, and the chattering
caused by unmodeled dynamics can be mitigated by appropriate designs
\cite{OHN:22}. In sliding-mode ESC, the optimization problem is recast as the tracking of a
monotonically increasing reference by the measured objective
\cite{KU:74,OHP:11,OPH:11}. Korovin and Utkin \cite{KU:74} proposed to solve the
multivariable problem by changing the search direction in space, without
specifying when the direction should change. Teixeira and \.{Z}ak
\cite{TZ:98} addressed this issue with a minimum-peak detector and hysteresis
devices; for $n$ inputs, $2n-1$ additional relays and parameters are needed,
and the residual oscillations depend on these parameters. Sliding modes
with a periodic switching function were used for optimum search by
Drakunov et al. \cite{DODA:95}. For scalar maps, the output-feedback designs
of \cite{OHP:11,OPH:11} use such a function to resolve the unknown
control direction and yield global convergence with residual oscillations
of the order of the switching parameter; a multivariable version with
simultaneous search is given in \cite{PODM:20}. Salamah and \"{O}zg\"{u}ner
\cite{SO:18} combined a periodic switching function with a cyclic search
that reduces the multivariable problem to a sequence of scalar ones. Their
sliding variable is the tracking error itself, and their analysis relies on
an assumption on the directional derivatives along the search directions,
which is difficult to verify when the map is unknown and restrictive when
the restriction of the map to a search direction has several extrema. Moreover, as shown in Section~\ref{sec:sim}, when the
reference is saturated their search stops, because the argument of the
switching function becomes constant. A cyclic search combined with
monitoring functions was proposed in \cite{AOH:20}, and a global
output-feedback scheme with source-seeking experiments in \cite{AOH:25}.

This paper develops a dither-free multivariable sliding-mode ESC with a periodic
switching function and cyclic search for static maps and for stable linear
dynamics of unknown order and relative degree in cascade with a static map.
Preliminary versions appeared in two conference papers: the static-map
controller was introduced in \cite{AOH:22}, and its time-scaling extension
to dynamic maps in \cite{AOH:24}. The analysis in those papers relied on an
assumption about low-controllability regions around directional extrema, and
it left the argument across search cycles and the robustness analysis for
dynamic maps to be completed; for the latter, it referred to
singular-perturbation results established for other classes of systems. The
present manuscript replaces that analysis. Its contributions are:
\begin{itemize}
\item a sliding variable with integral action, which removes the tracking
  error in finite time while a sliding mode is maintained and the reference
  is attainable, and which keeps the search active when the reference is
  saturated above the optimum (Section~\ref{sec:controller});
\item a convergence analysis for static maps that only requires the
  maximizer to be the unique stationary point of a smooth coercive map and a
  lower bound on the gradient outside a neighborhood of it
  (Assumptions (A1)--(A4)); no condition is imposed on directional
  derivatives or directional extrema;
\item a cycle-wise proof, without averaging, of finite-time entrance into
  an arbitrary neighborhood of the maximizer, with an explicit ultimate
  bound $\mathcal{O}(\Delta^2+\varepsilon)$ on the optimality gap, where
  $\Delta$ is the neighborhood size and $\varepsilon$ the switching
  parameter; the bound becomes $\mathcal{O}(\varepsilon)$ for
  $\Delta=\mathcal{O}(\sqrt{\varepsilon})$ (Theorem~\ref{thm:static});
\item for dynamic maps, a consistent time-scaling of all controller
  parameters, a nonsingular steady-state gain condition whose importance
  is demonstrated by a counterexample,
  and a boundary-layer analysis that yields practical sliding and an
  ultimate bound with explicit joint dependence on the time-scale and
  switching parameters (Theorem~\ref{thm:dynamic});
\item numerical studies that compare the scheme with \cite{SO:18} with and
  without reference saturation and examine the influence of $\varepsilon$,
  of measurement noise, of the initial condition, of the number of inputs,
  and, for dynamic maps, of the relative degree and of the time-scale
  parameter.
\end{itemize}

\paragraph{Notation} Double bars $\|x\|$ denote the Euclidean norm of a vector $x$ and
$\|A\|$ the induced norm of a matrix $A$; $\sigma_{\min}(A)$ is the smallest
singular value. $a_1,\dots,a_n$ is the canonical basis of $\R^n$. For a
$C^2$ function $h:\R^n\to\R$, $\nabla h$ and $\nabla^2 h$ are its gradient and
Hessian and $\partial_i h:=\partial h/\partial z_i$. $\sgn(\cdot)$ is the
sign function with $\sgn(0)=0$, and $\SGN(\cdot)$ is its Filippov
set-valued extension ($\SGN(0)=[-1,1]$). $\dist(x,\varepsilon\Z)$ is the
distance from $x\in\R$ to the set of integer multiples of $\varepsilon$,
and $\lfloor x\rfloor$ is the largest integer not exceeding $x$.
Solutions of differential equations with discontinuous right-hand sides are
understood in the sense of Filippov \cite{Filippov:88}.

%=============================================================================
\section{Problem formulation}
\label{sec:problem}
%=============================================================================

Consider the multi-input single-output (MISO) static map
\begin{equation}
y=h(z),
\label{eq:map}
\end{equation}
where $z\in\R^n$ is the plant input, $y\in\R$ the measured output and
$h:\R^n\to\R$ the unknown objective function. The plant is the map
\eqref{eq:map} alone. To obtain a continuous plant input, an integrator is
included in the controller: $z$ is redefined as the state of this
integrator and the signal $u\in\R^n$ that drives it becomes the control
variable, so that the extremum seeking problem is recast as
\begin{align}
\dot{z}&= u, \label{eq:plant1}\\
y&= h(z). \label{eq:plant2}
\end{align}
The integrator \eqref{eq:plant1} is thus part of the controller, not of the
plant, and $z(0)$ is the initial value of the plant input. The objective is
to design an output-feedback law for $u$
that drives $y$, from any initial condition, to an arbitrarily small
neighborhood of the maximum of $h$ and keeps it there. Minimization is
handled by replacing $h$ with $-h$.

\begin{newtext}
Since $h$ is unknown and only $y$ is measured, this objective can be
achieved only for a suitable class of maps, which is defined by the four
assumptions below. They ensure, in this order, that the output varies
smoothly with the input, that the search cannot be trapped at a point other
than the maximizer, that the maximum exists and the search takes place in a
bounded region, and that, away from the maximizer, there is always a search
direction along which the output can be increased at a known minimum rate.
The first three are qualitative properties of the map:

\begin{assumption}[Smoothness]
$h\in C^2(\R^n,\R)$.
\end{assumption}
\begin{assumption}[Unique stationary point]
There is $z^*\in\R^n$ such that
$\nabla h(z)=0$ if and only if $z=z^*$. We write $y^*:=h(z^*)$.
\end{assumption}
\begin{assumption}[Coercivity]
$h(z)\to-\infty$ as $\|z\|\to\infty$, that is, $-h$ is
radially unbounded.
\end{assumption}
Only the last assumption involves a constant, $L_\Delta$, that enters the design. This is stated outside a neighborhood of the maximizer,
whose size $\Delta$ is chosen by the designer and determines the accuracy
of the search (Theorem~\ref{thm:static}). For $\Delta>0$, let
$\D_\Delta:=\{z:\|z-z^*\|<\Delta/2\}$ be the open ball of diameter $\Delta$
centered at $z^*$.
\begin{assumption}[Gradient lower bound]
For the chosen $\Delta>0$, a constant
$L_\Delta>0$ is known such that $\|\nabla h(z)\|\geq L_\Delta$ for all
$z\notin\D_\Delta$.
\end{assumption}

Under (A1) and (A3), every superlevel set $\{z:h(z)\geq c\}$ is compact and
$h$ attains its maximum, at which $\nabla h=0$; by (A2) the maximum is
attained only at $z^*$, so $z^*$ is the unique global maximizer. Assumption
(A2) is stronger than uniqueness of the maximizer: it also excludes other
local maxima, minima and saddle points. It is exactly this property, and not
uniqueness of the maximizer alone, that rules out spurious equilibria of a
cyclic search. On every compact set $\K$, (A1)--(A2) imply that
$\|\nabla h\|$ has a positive minimum on $\K\setminus\D_\Delta$; (A4) only
requires that a lower bound be known and, for the global result, that it
hold on the whole of $\R^n\setminus\D_\Delta$, i.e., that the gradient
does not vanish at infinity. This holds for the maps of
Section~\ref{sec:sim}, but it must be checked: for the Rosenbrock-type
map \eqref{eq:rosen}, $\|\nabla h\|=1$ along the whole parabola
$z_2=z_1^2+1/2$, so $L_\Delta<1$ for every $\Delta$, however large.
$L_\Delta$ is a design constant that tends to zero as
$\Delta\to0$, at the price of a larger control gain (see \eqref{eq:rho}).

Although $h$ is unknown, the design uses the constant $L_\Delta$ and, for
the choice of $T_s$ and $\varepsilon$ in Theorem~\ref{thm:static}, an upper
bound $M_H$ of the Hessian on the region of interest. As usual in
sliding-mode control, the map is thus assumed to belong to a class
described by known bounds (a curvature bound is also the standing
assumption of the data-driven scheme of \cite{KPCD:24}); neither the map, nor its gradient, nor the
location or value of its maximum is used.

Assumption (A4) concerns only the norm of the gradient. In contrast with
\cite{SO:18} and with the low-controllability assumption of the preliminary
versions \cite{AOH:20,AOH:22,AOH:24}, nothing is assumed about the
directional derivatives $\partial_i h$ or about the number or location of
the extrema of $h$ restricted to a coordinate line. For instance, for the
Rosenbrock-type map of Section~\ref{sec:sim},
$\partial_1h(z)=2z_1(2z_2-2z_1^2-1)$, so for every fixed $z_2>1/2$ the
restriction to the $z_1$-axis has two maxima and one minimum.
\end{newtext}

Differentiating \eqref{eq:plant2} along \eqref{eq:plant1},
\begin{equation}
\dot{y}=\nabla h(z)^{T}u=\sum_{i=1}^n k_{p_i}(z)\,u_i,\qquad
k_{p_i}(z):=\partial_i h(z),
\label{eq:ydot}
\end{equation}
so the ESC problem is an output tracking problem whose high-frequency gain
(HFG) vector $k_p(z):=\nabla h(z)^T$ is state dependent, unknown, and changes
sign around the maximizer and around every directional extremum; the signs
of $k_{p_i}$ play the role of unknown control directions \cite{OHP:11}.

%=============================================================================
\section{Controller}
\label{sec:controller}
%=============================================================================

\begin{figure}[!t]
\centering
\includegraphics[width=\textwidth]{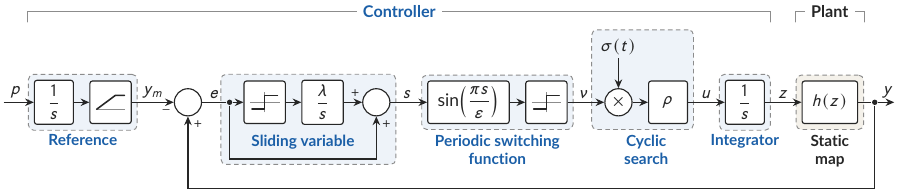}
\caption{Block diagram of the multivariable extremum seeking controller
\eqref{eq:control}--\eqref{eq:sigma}: reference generator \eqref{eq:ref}
with optional saturation, sliding variable with integral action
\eqref{eq:s}, periodic switching function, and cyclic search
\eqref{eq:sigma} with modulation gain $\rho$, and the integrator
\eqref{eq:plant1} that generates the plant input $z$. The plant is the
static map \eqref{eq:map}, and only its output $y$ is fed back. The cyclic
search signal $\sigma(t)$ is shown in Figure~\ref{fig:sigma}.}
\label{fig:block}
\end{figure}

\begin{figure}[!htb]
\centering
\includegraphics{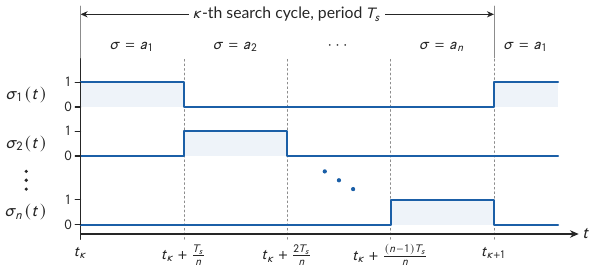}
\caption{Cyclic search signal \eqref{eq:sigma} over the $\kappa$-th search
cycle. The component $\sigma_i$ equals one during the $i$th sub-interval,
of length $T_s/n$, and zero otherwise, so that $\sigma(t)=a_i$ there and
only the input $u_i$ is active; the sequence repeats with period $T_s$.}
\label{fig:sigma}
\end{figure}

The proposed controller is shown in Figure~\ref{fig:block}. It consists of
the integrator \eqref{eq:plant1}, which generates the plant input $z$, and
of the switching law that drives it,
\begin{equation}
u(t)=\rho\,\sigma(t)\,\sgn\!\left(\sin\!\left[\frac{\pi}{\varepsilon}\,s(t)\right]\right),
\label{eq:control}
\end{equation}
where $\varepsilon>0$ is the switching parameter, $\rho>0$ the modulation
gain (designed in \eqref{eq:rho}), $\sigma(t)\in\R^n$ the cyclic search
direction, and $s$ the sliding variable with integral action
\begin{equation}
s(t):=e(t)+\lambda\int_0^t\sgn\big(e(\tau)\big)\,d\tau,\qquad
e(t):=y(t)-y_m(t),
\label{eq:s}
\end{equation}
with $\lambda>0$. The reference $y_m$ is a ramp, optionally saturated:
\begin{equation}
\dot{y}_m(t)=
\begin{cases} p, & y_m(t)<y_{\rm sat},\\ 0, & y_m(t)=y_{\rm sat},\end{cases}
\qquad y_m(0)=y_{m0}\leq y_{\rm sat},
\label{eq:ref}
\end{equation}
with $p>0$; without saturation, $y_{\rm sat}=+\infty$. The cyclic search
activates one input at a time: for a period $T_s>0$ divided into $n$
sub-intervals of length $T_s/n$,
\begin{equation}
\sigma(t)=a_i\quad\text{for } t\in\Big[(\kappa-1)T_s+(i-1)\tfrac{T_s}{n},\;(\kappa-1)T_s+i\tfrac{T_s}{n}\Big),\quad
i=1,\dots,n,\;\kappa=1,2,\dots
\label{eq:sigma}
\end{equation}
The $\kappa$-th search cycle starts at $t_\kappa:=(\kappa-1)T_s$.
Figure~\ref{fig:sigma} shows the components of
$\sigma(t)=(\sigma_1(t),\dots,\sigma_n(t))$ over one search cycle.

\paragraph{Mechanism} Let $\nu:=\sgn(\sin(\pi s/\varepsilon))$. When the
$i$th direction is active, \eqref{eq:ydot}--\eqref{eq:s} give
\begin{equation}
\dot{s}=\rho\,k_{p_i}(z)\,\nu-\dot{y}_m+\lambda\sgn(e).
\label{eq:sdot}
\end{equation}
The function $\nu$ is constant between consecutive levels $k\varepsilon$,
$k\in\Z$, and changes sign across each of them. Whatever the sign of
$k_{p_i}$, every second level is attracting when $\rho|k_{p_i}|$ dominates
the remaining terms (Proposition~\ref{prop:static}); a sliding motion then
occurs on it, $\dot{s}=0$, and \eqref{eq:s} gives $\dot{e}=-\lambda\sgn(e)$:
the tracking error vanishes in finite time and the output follows the
increasing reference, i.e., it increases along the active direction. Near an
extremum along the active direction, $|k_{p_i}|$ becomes small,
controllability is lost and $s$ drifts through the levels; after the
direction changes, tracking resumes if the new direction is controllable.

\begin{remark}[Role of the integral action]\label{rem:SO18}
With $\lambda=0$, \eqref{eq:s} reduces to $s=e$, the sliding variable used
in \cite{SO:18}. Sliding then gives $\dot{e}=0$, so the initial tracking
error and the error left after each reaching phase persist; moreover, after
saturation of $y_m$ one has $\dot{s}=\dot{y}$, so that, once sliding is
lost and the output stalls, the argument of the switching function stops
evolving and the search may stagnate, as observed in
Figure~\ref{fig:comparison}. With $\lambda>0$, after the reference
transient one has $\dot{s}=\dot{y}-c$ with $c\geq\lambda>0$ (see
\eqref{eq:identity}), so $s$ keeps moving through the switching levels
whenever the output stalls, and the switching function keeps exploring the
active direction even when $y_m$ is constant. The integral action does not make the search faster: for a given
gain $\rho$, \eqref{eq:rho} fixes the budget $p+\lambda$, and with
$\lambda=0$ the whole budget can be assigned to the reference slope
(Section~\ref{sec:sim-static}). Its benefits are the removal of the
tracking error for a given reference and the tolerance to reference
saturation.
\end{remark}

\paragraph{Modulation gain} Fix $\Delta>0$ and let $L_\Delta$ be as in
(A4). With $\gamma>0$, the modulation gain is
\begin{equation}
\rho=\frac{p+\lambda}{L}+\gamma,\qquad L:=\frac{L_\Delta}{2\sqrt{n}}.
\label{eq:rho}
\end{equation}
The factor $1/(2\sqrt n)$ arises because, outside $\D_\Delta$, at least
one component of the gradient satisfies $|\partial_jh|\geq L_\Delta/\sqrt n$
(Section~\ref{sec:static}). Since $\rho$ is constant, $\|u(t)\|\leq\rho$.

\begin{newtext}
\begin{remark}[Implementation of the unbounded variables]\label{rem:wrap}
After the output has entered the neighborhood of the maximum, the integral
in \eqref{eq:s} decreases linearly and $s(t)\to-\infty$
(Theorem~\ref{thm:static}(i)); this is the mechanism that keeps the search
active. Because $\sin(\pi s/\varepsilon)$ is $2\varepsilon$-periodic in
$s$, the control \eqref{eq:control} is unchanged if $s$ is replaced by the
wrapped variable $s_w:=s-2\varepsilon\lfloor s/(2\varepsilon)\rfloor\in[0,2\varepsilon)$,
or if the integral term $\lambda\int\sgn(e)$ of \eqref{eq:s} is reset modulo
$2\varepsilon$. For a saturated reference, this implementation avoids
unbounded controller states. For an unsaturated reference, $y_m$ and $e$
remain unbounded, although the wrapped switching phase is bounded.
\end{remark}

\begin{remark}[Reference saturation]\label{rem:sat}
Saturating $y_m$ keeps the reference bounded but requires
$y_{\rm sat}>y^*$, i.e., an upper estimate of the optimal value. If
$y_{\rm sat}<y^*$, once $y$ reaches $y_{\rm sat}$ the error $e$ can become
nonnegative and the sliding mode regulates $y$ at $y_{\rm sat}$, so the
optimum is not reached. When no upper estimate of $y^*$ is available, the
reference should not be saturated; Remark~\ref{rem:wrap} still applies.
\end{remark}
\end{newtext}

%=============================================================================
\section{Analysis for static maps}
\label{sec:static}
%=============================================================================

\begin{newtext}
\subsection{Preliminaries}

The closed loop \eqref{eq:plant1}--\eqref{eq:sigma} has a right-hand side
that is discontinuous in $(z,s,t)$ and bounded by $\rho$ in the $z$
component and by $1$ in the component of the integral in \eqref{eq:s}. By Filippov's theorem
\cite{Filippov:88}, solutions exist on $[0,\infty)$ for every initial
condition. They need not be unique: the levels $s=k\varepsilon$ can be
repelling, and a Filippov solution starting on a repelling level may leave
it in either direction or remain on it. All results below hold for every
Filippov solution.

Let $T_0:=\max\{0,(y^*-y_{m0})/p\}$. If $y_{\rm sat}>y^*$ (or there is no
saturation), then $y_m(t)>y^*\geq y(t)$ for $t>T_0$, hence $e(t)<0$,
$\sgn(e)=-1$ and, from \eqref{eq:s}, for all $t\geq t'\geq T_0$,
\begin{equation}
y(t)-y(t')=s(t)-s(t')+\int_{t'}^{t}c(\tau)\,d\tau,\qquad c:=\dot{y}_m+\lambda .
\label{eq:identity}
\end{equation}
Let $T_1:=(y_{\rm sat}-y_{m0})/p$ be the saturation time if $y_m$ is
saturated, and $T_1:=T_0$ otherwise. For $t\geq T_1$, $c$ is constant, with
$c=\lambda$ (saturated reference) or $c=p+\lambda$ (unsaturated), so that
\begin{equation}
\lambda\leq c\leq p+\lambda \qquad\text{for } t\geq T_1 .
\label{eq:c}
\end{equation}
Identity \eqref{eq:identity} is the backbone of the analysis: the output can
only decrease while $s$ decreases faster than the rate $c$.

\begin{proposition}[Basic properties]\label{prop:static}
Consider \eqref{eq:plant1}--\eqref{eq:sigma} with constant $\rho>0$ and
$y_{\rm sat}>y^*$ (if saturated). Then:
\begin{enumerate}
\item[(a)] every Filippov solution satisfies $\|z(t)-z(0)\|\leq\rho t$ for
  all $t\geq0$; in particular no finite escape time occurs;
\item[(b)] let $[t_a,t_b]\subset[T_1,\infty)$ lie in one sub-interval of
  \eqref{eq:sigma}, with active direction $i$, and suppose that
  $\rho\,|\partial_ih(z(t))|\geq c+\beta$ on $[t_a,t_b]$ for some $\beta>0$.
  Then the level $s=k\varepsilon$ is attracting if
  $(-1)^k\sgn(\partial_ih)=-1$ and repelling otherwise. If $s(t_a)$ is not
  on a repelling level and $t_b-t_a\geq\varepsilon/\beta$, an attracting
  level is reached at some
  $t_r\leq t_a+\varepsilon/\beta$, the sliding motion persists on
  $[t_r,t_b]$, and $\dot{y}=c$ almost everywhere on $[t_r,t_b]$. For every
  Filippov solution,
  \begin{equation}
  y(t)-y(t_a)\;\geq\;c\,(t-t_a)-2\varepsilon,\qquad t\in[t_a,t_b].
  \label{eq:gain}
  \end{equation}
\end{enumerate}
\end{proposition}

\begin{proof}
(a) follows from $\|\dot z\|=\|u\|\leq\rho$. (b) Let $\ell\in\Z$ be such that
$s(t)\in(\ell\varepsilon,(\ell+1)\varepsilon)$. There $\nu=(-1)^\ell$ and,
since $\sgn(e)=-1$, \eqref{eq:sdot} reads
$\dot{s}=\rho\,\partial_ih(z)\,(-1)^\ell-c$. Because
$\rho|\partial_ih|\geq c+\beta$, the sign of $\dot s$ is
$\varsigma:=(-1)^\ell\sgn(\partial_ih)$ and $|\dot{s}|\geq\beta$. Choose
the endpoint towards which $s$ moves: $k:=\ell+1$ if $\varsigma=1$ and
$k:=\ell$ if $\varsigma=-1$; in both cases $(-1)^k\sgn(\partial_ih)=-1$.
With $V:=\frac12(s-k\varepsilon)^2$,
\[
\dot{V}=(s-k\varepsilon)\dot{s}=-|s-k\varepsilon|\,|\dot{s}|\leq-\beta\sqrt{2V},
\]
so $V$ reaches zero within $|s(t_a)-k\varepsilon|/\beta\leq\varepsilon/\beta$.
The integer $k$ is not chosen freely: it is determined by the interval that
contains $s$ and by the (unknown) sign of $\partial_ih$, which is only needed
in the analysis. At a level $k\varepsilon$ with
$(-1)^k\sgn(\partial_ih)=-1$ one has $\dot s>0$ just below and $\dot s<0$
just above, so the level is attracting; at the other levels both vector
fields point away. Since $|\partial_ih|>0$ on $[t_a,t_b]$, its sign, and
hence the attracting or repelling character of each level, does not change,
and the sliding motion persists. During sliding $\dot{s}=0$, and
\eqref{eq:identity} gives $\dot y=c$. Finally, for any Filippov solution,
let $k\varepsilon$ be the highest attracting level with
$k\varepsilon\leq s(t_a)$; then $s(t_a)-k\varepsilon<2\varepsilon$, and $s$
cannot cross $k\varepsilon$ downwards because $\dot s\geq\beta$ in
$((k-1)\varepsilon,k\varepsilon)$. Hence $s(t)-s(t_a)>-2\varepsilon$, and
\eqref{eq:gain} follows from \eqref{eq:identity}.
\end{proof}

\begin{remark}[Reaching time]\label{rem:reach}
Under \eqref{eq:rho}, if $|\partial_ih|\geq L$ then
$\rho|\partial_ih|-c\geq p+\lambda+\gamma L-c\geq\gamma L$, so one can take
$\beta=\gamma L$ and the reaching time is at most $\varepsilon/(\gamma L)$.
If a lower bound $\underline{k}_p$ of $|\partial_i h|$ is known on the
interval, the less conservative bound
$\varepsilon/(\rho\underline{k}_p-(p+\lambda))$ holds whenever the denominator is
positive. These bounds replace the estimate $\varepsilon/(L_h\rho+p)$ of the
preliminary version \cite{AOH:22}, which treated $\dot s$ as constant and
omitted the integral term.
\end{remark}

\subsection{Output variation during a directional search}

The key technical step is to bound how much the output can decrease during a
directional search in which controllability is lost, i.e., while $s$ moves
through the levels $k\varepsilon$ and the active input oscillates. The lemma
is stated for a switching argument corrupted by a bounded perturbation $d$;
the static case corresponds to $d\equiv0$, and the general case is used for
dynamic maps in Section~\ref{sec:dynamic}.

\begin{lemma}[Output variation within a directional search]\label{lem:loss}
Let $W=[t_a,t_b]$ be an interval on which the active direction $i$ is fixed
and suppose that, on $W$,
\[
\dot{z}=\rho\,a_i\,\nu,\qquad
\nu(t)\in\SGN\!\big(\sin[\pi(\bar{s}(t)+d(t))/\varepsilon]\big),\qquad
\bar{s}(t)=h(z(t))-c\,t+\text{const},
\]
where $c\in[\lambda,p+\lambda]$ is constant and $d$ is continuous with
$|d(t)|\leq\bar{d}$. Let $z(t)\in\K$ for $t\in W$, with $\K$ compact, and
$M:=\max_{z\in\K}|\partial^2h(z)/\partial z_i^2|$. Assume
\begin{equation}
\bar{d}\leq\varepsilon/8,\qquad \varepsilon\leq\lambda^2/(16M\rho^2).
\label{eq:lem-cond}
\end{equation}
Then:
\begin{enumerate}
\item[(a)] if $\rho|\partial_ih(z(t))|\geq c+\beta$ on $W$ for some $\beta>0$,
  then $h(z(t))-h(z(t_a))\geq c(t-t_a)-2\varepsilon$ for all $t\in W$;
\item[(b)] in all cases, $h(z(t))-h(z(t_a))\geq-\ell(\varepsilon,\bar d,t-t_a)$ for all
  $t\in W$, where
  \begin{equation}
  \ell(\varepsilon,\bar d,\tau):=4\varepsilon+\mu\Big(1+\frac{3(p+\lambda)\tau}{2\varepsilon}\Big),\qquad
  \mu:=4\bar d+\frac{32M\rho^2\varepsilon^2}{\lambda^2}.
  \label{eq:ell}
  \end{equation}
\end{enumerate}
\end{lemma}

The proof is given in Appendix~\ref{app:loss}. Part (b) states that the
output may decrease during a directional search by at most
$\mathcal{O}(\varepsilon)$ plus a term that grows with the duration of the
search at a rate $\mathcal{O}(M\rho^2(p+\lambda)\varepsilon/\lambda^2)$ (and
$\mathcal{O}(\bar d/\varepsilon)$ under perturbations). The proof groups
consecutive crossings of the levels in pairs: within a pair the active input
moves back and forth, and the net change of the output is nonnegative up to
a term caused by the variation of $\partial_ih$ along the short path
travelled, which is bounded through $M$. This is the deterministic
counterpart of the fact that, when controllability is lost, the oscillating
input drifts on average in the ascent direction.

\subsection{Global convergence and residual set}

Let $\mathcal{Z}_0\subset\R^n$ be a compact set of initial conditions. With
$\rho$ given by \eqref{eq:rho}, define
\begin{equation}
h_{\min}:=\min\Big\{\min_{\|z-z^*\|\leq\Delta/2}h(z),\;
\min\{h(\zeta):\dist(\zeta,\mathcal{Z}_0)\leq\rho(T_1+1)\}\Big\},\qquad
\K:=\{z:h(z)\geq h_{\min}-1\},
\label{eq:K}
\end{equation}
which is compact by (A3), and $M_H:=\max_{z\in\K}\|\nabla^2h(z)\|$.
Let
\begin{equation}
\ell_0:=\ell(\varepsilon,0,T_s/n)
=4\varepsilon+\frac{32M_H\rho^2\varepsilon^2}{\lambda^2}+\frac{48(p+\lambda)M_H\rho^2\varepsilon\,T_s}{n\lambda^2}.
\label{eq:ell0}
\end{equation}

\begin{theorem}[Static maps]\label{thm:static}
Let (A1)--(A4) hold, fix $\Delta>0$, $p,\lambda,\gamma>0$, let $\rho$ be
given by \eqref{eq:rho}, and, if $y_m$ is saturated, let $y_{\rm sat}>y^*$.
Suppose that $T_s$ and $\varepsilon$ satisfy
\begin{align}
&\text{(C1)}\quad T_s\leq\min\Big\{1,\frac{L_\Delta}{2\sqrt{n}\,M_H\,\rho}\Big\}, &
&\text{(C2)}\quad \varepsilon\leq\frac{\lambda^2}{16M_H\rho^2}, \notag\\
&\text{(C3)}\quad 2\varepsilon+(n-1)\,\ell_0\leq\frac{\lambda T_s}{2n}, &
&\text{(C4)}\quad 2n\,\ell_0<1. \label{eq:C}
\end{align}
Then, for every $z(0)\in\mathcal{Z}_0$ and every Filippov solution of
\eqref{eq:plant1}--\eqref{eq:sigma}:
\begin{enumerate}
\item[(i)] $z(t)\in\K$ for all $t\geq0$; $z$, $u$ and $y$ are bounded,
  $y_m$ and $e$ are bounded if the reference is saturated, and
  $s(t)\to-\infty$ linearly;
\item[(ii)] $\D_\Delta$ is reached in finite time: $z(t_{\kappa_0})\in\D_\Delta$ for some
  cycle $\kappa_0$ with $t_{\kappa_0}\leq T_1+T_s+2n\,(y^*-h_{\min})/\lambda$;
\item[(iii)] for all $t\geq t_{\kappa_0}$,
  \begin{equation}
  0\leq y^*-y(t)\leq\frac{M_H\Delta^2}{8}+2n\,\ell_0 .
  \label{eq:ultimate}
  \end{equation}
\end{enumerate}
If $\|\nabla^2h(z)\|\leq M_H$ for all $z\in\R^n$, conditions (C1)--(C4) do
not depend on $\mathcal{Z}_0$, and the result is global. Otherwise it is
semi-global: for every compact set of initial conditions there are $T_s$
and $\varepsilon$ such that (i)--(iii) hold.
\end{theorem}

\begin{proof}
\emph{Step 0 (before $T_1$).} By Proposition~\ref{prop:static}(a),
$\|z(t)-z(0)\|\leq\rho(T_1+1)$ for $t\leq T_1+1$, so $z(t)\in\K$ and
$h(z(t))\geq h_{\min}$ on $[0,T_1+1]$. Let $\kappa=1$ denote, from now on,
the first cycle with $t_\kappa\geq T_1$ (so $t_1\leq T_1+T_s\leq T_1+1$) and set
$Y_\kappa:=y(t_\kappa)$; thus $Y_1\geq h_{\min}$. For $t\geq T_1$,
\eqref{eq:identity}--\eqref{eq:c} hold with constant $c$, and the closed loop
during each sub-interval is of the form in Lemma~\ref{lem:loss} with $d\equiv0$
and $\bar s=s$.

\emph{Step 1 (one cycle).} Consider a cycle $\kappa$ such that $z(t)\in\K$
on $[t_\kappa,t_{\kappa+1}]$. Condition \eqref{eq:lem-cond} holds by (C2)
and $\bar d=0$. By Lemma~\ref{lem:loss}(b) applied to each sub-interval,
\begin{equation}
y(t)\geq Y_\kappa-n\ell_0,\qquad t\in[t_\kappa,t_{\kappa+1}].
\label{eq:cycleloss}
\end{equation}
If, in addition, $z(t_\kappa)\notin\D_\Delta$, then by (A4)
$\|\nabla h(z(t_\kappa))\|\geq L_\Delta$, so some $j$ satisfies
$|\partial_jh(z(t_\kappa))|\geq L_\Delta/\sqrt n$. Along the cycle
$\|\dot z\|\leq\rho$ and the trajectory remains in $\K$, so
$\|\nabla h(z(t))-\nabla h(z(t_\kappa))\|\leq M_H\rho T_s$ and, by (C1),
$|\partial_jh(z(t))|\geq L_\Delta/\sqrt n-M_H\rho T_s\geq L$ on the whole
cycle. By \eqref{eq:rho}, $\rho|\partial_jh|\geq p+\lambda+\gamma L\geq
c+\gamma L$, so Lemma~\ref{lem:loss}(a) (equivalently
\eqref{eq:gain}) gives a gain of at least $cT_s/n-2\varepsilon\geq\lambda
T_s/n-2\varepsilon$ over the $j$th sub-interval, while each of the other
$n-1$ sub-intervals loses at most $\ell_0$. Hence, by (C3),
\begin{equation}
Y_{\kappa+1}\geq Y_\kappa+\frac{\lambda T_s}{n}-2\varepsilon-(n-1)\ell_0\geq
Y_\kappa+\frac{\lambda T_s}{2n}.
\label{eq:cyclegain}
\end{equation}

\emph{Step 2 (invariance of $\K$).} Let $\kappa_0$ be the first cycle with
$z(t_{\kappa_0})\in\D_\Delta$ ($\kappa_0=\infty$ if there is none), and set
$y_\Delta:=\min_{\|z-z^*\|\leq\Delta/2}h(z)\geq h_{\min}$. As long as the
trajectory stays in $\K$, Step~1 gives: $Y_\kappa\geq Y_1$ for
$\kappa\leq\kappa_0$ (by \eqref{eq:cyclegain}), and $Y_\kappa\geq
y_\Delta-n\ell_0$ for $\kappa\geq\kappa_0$. The latter follows by induction:
if $z(t_\kappa)\in\D_\Delta$, then $Y_\kappa\geq y_\Delta$ and
$Y_{\kappa+1}\geq Y_\kappa-n\ell_0$ by \eqref{eq:cycleloss}; otherwise
$Y_{\kappa+1}\geq Y_\kappa$ by \eqref{eq:cyclegain}. With
\eqref{eq:cycleloss},
\begin{equation}
y(t)\geq\min\{Y_1,\,y_\Delta\}-2n\ell_0\geq h_{\min}-2n\ell_0>h_{\min}-1
\label{eq:lowerbound}
\end{equation}
by (C4). Inequality (\ref{eq:cycleloss}) also holds for any initial portion of a search cycle contained in $\K$, since Lemma \ref{lem:loss}(b) applies to truncated directional-search intervals and at most \(n\) such intervals are involved. If the trajectory left $\K$, there would be a first time $t_e$
with $h(z(t_e))=h_{\min}-1$; the argument above applies on $[0,t_e]$ and
contradicts \eqref{eq:lowerbound}. Hence $z(t)\in\K$ for all $t\geq 0$.

\emph{Step 3 (finite-time entrance).} For $\kappa<\kappa_0$,
\eqref{eq:cyclegain} gives $Y_\kappa\geq Y_1+(\kappa-1)\lambda T_s/(2n)$, while
$Y_\kappa\leq y^*$. Hence
$\kappa_0-1\leq 2n(y^*-h_{\min})/(\lambda T_s)$ and
$t_{\kappa_0}\leq t_1+(\kappa_0-1)T_s\leq T_1+T_s+2n(y^*-h_{\min})/\lambda$.

\emph{Step 4 (ultimate bound).} By (A2), $\nabla h(z^*)=0$; Taylor's formula
on the ball $\{\|z-z^*\|\leq\Delta/2\}\subset\K$ gives $y_\Delta\geq
y^*-M_H\Delta^2/8$. By Step~2, $y(t)\geq y_\Delta-2n\ell_0$ for $t\geq
t_{\kappa_0}$, which is \eqref{eq:ultimate}.

\emph{Step 5 (signals).} $z\in\K$ is bounded, so are $y$, $u$ ($\|u\|\leq\rho$)
and $y_m$ if saturated. For $t\geq T_0$, $y_m(t)>y^*$ and $e\in[\min_\K
h-y_m(t),0)$. From \eqref{eq:s}, $s(t)=e(t)-\lambda(t-T_0)+s(T_0)-e(T_0)$
for $t\geq T_0$, so $s(t)\to-\infty$ linearly (Remark~\ref{rem:wrap}).
If $\nabla^2 h$ is bounded on $\R^n$, $M_H$ can be taken independently of
$\K$, and (C1)--(C4) no longer depend on $\mathcal{Z}_0$.
\end{proof}

\begin{remark}[Scaling of the residual set]\label{rem:scaling}
Bound \eqref{eq:ultimate} is stated first in terms of both $\Delta$ and
$\varepsilon$, as the parameters are coupled through $\rho$. Suppose
that the maximum is nondegenerate, $\nabla^2h(z^*)<0$, and that (A4) holds for some fixed neighborhood of the maximizer. Then, by local nondegeneracy and the gradient lower bound outside that neighborhood, one can take $L_\Delta=\alpha\Delta$ for sufficiently small \(\Delta\) and some \(\alpha>0\). Suppose in addition that the Hessian bound $M_H$ can be chosen uniformly with respect to $\Delta$. The latter is immediate when the Hessian is globally bounded; otherwise the set $\K$ in \eqref{eq:K} depends on $\rho$, which grows as $\Delta$ decreases, and $M_H$ may grow with it. Then
\eqref{eq:rho} gives $\rho=\mathcal{O}(1/\Delta)$. Choose
$T_s=c_T\Delta^2$ and then $\varepsilon=\theta\Delta^2$, with fixed constants
$c_T>0$ and $\theta>0$ chosen sufficiently small, in this order. Since
$\rho^2T_s=\mathcal{O}(1)$, \eqref{eq:ell0} gives
$\ell_0=\mathcal{O}(\varepsilon)$, conditions (C1)--(C4) hold for
sufficiently small $\Delta$, and \eqref{eq:ultimate} becomes
$y^*-y(t)=\mathcal{O}(\Delta^2)=\mathcal{O}(\varepsilon)$, that is,
$\Delta=\mathcal{O}(\sqrt{\varepsilon})$ yields an $\mathcal{O}(\varepsilon)$
optimality gap. The price is the gain $\rho=\mathcal{O}(\varepsilon^{-1/2})$.
The constants in (C1)--(C4) result from worst-case estimates and are
conservative; in Section~\ref{sec:sim} larger values of $T_s$ and
$\varepsilon$ are used successfully.
\end{remark}

\begin{remark}[Directional extrema and the role of the cycle]\label{rem:directional}
Within a single directional search the output may stall at, or oscillate
around, a directional extremum, and Lemma~\ref{lem:loss}(b) only guarantees
that it does not deteriorate by more than $\ell_0$. Progress is guaranteed at
the level of the cycle: outside $\D_\Delta$, the direction $j$ of largest
$|\partial_jh|$ at the start of the cycle stays controllable during the whole
cycle because the cycle is short relative to the variation of the gradient
(C1), and the corresponding sub-interval yields the gain
$\lambda T_s/n-2\varepsilon$. This replaces the previous argument
\cite{AOH:22}, which required each directional maximum to be reached within
its sub-interval and inferred global convergence by continuity. It is
also why no assumption on directional derivatives is needed.
\end{remark}

\begin{remark}[Convergence time]
By Step~3, the entrance time is bounded by $T_1+T_s+2n(y^*-h_{\min})/\lambda$,
which depends on the initial condition through $h_{\min}$; it is therefore
finite for every initial condition but not uniform over unbounded sets of
initial conditions. While the reference is tracked ($e=0$), the
output increases at rate $p$; while $e<0$ and sliding persists, it increases
at rate $c=\dot y_m+\lambda$, i.e., $p+\lambda$ before and $\lambda$ after
saturation of the reference. In practice the convergence time is therefore
governed by $p$, $\lambda$, $y_{m0}$ and the number of controllability losses.
\end{remark}
\end{newtext}

%=============================================================================
\section{Extension to dynamic maps with uncertain relative degree}
\label{sec:dynamic}
%=============================================================================

\subsection{Plant and assumptions}

Consider now a plant formed by an uncertain stable linear system in
cascade with the map, with plant input $v\in\R^n$. As in
Section~\ref{sec:problem}, $v$ is generated by an integrator that belongs
to the controller, so that the problem reads
\begin{align}
\dot{v}&=u, \label{eq:dyn1}\\
\dot{x}&=Ax+Bv, \label{eq:dyn2}\\
z&=Cx, \label{eq:dyn3}\\
y&=h(z), \label{eq:dyn4}
\end{align}
with $u,v,z\in\R^n$, $x\in\R^{n_x}$, $A\in\R^{n_x\times n_x}$,
$B\in\R^{n_x\times n}$ and $C\in\R^{n\times n_x}$. The plant is
\eqref{eq:dyn2}--\eqref{eq:dyn4}; its order $n_x$ and the
relative degree of $(A,B,C)$ are unknown, and only $y$ is measured. The
controller integrator \eqref{eq:dyn1} makes the plant input $v$
continuous, so that the high-frequency switching is
confined to $u$, which attenuates chattering \cite{Uetal:99}; it also
increases the relative degree from $u$ to $y$ by one \cite{L:03}.

\begin{newtext}
\begin{assumption}[Stability]
$(A,B,C)$ belongs to a known compact set $\Omega$ and
$A$ is Hurwitz for every element of $\Omega$. The uncertainty set \(\Omega\) is defined for a fixed plant order \(n_x\), which need not be known to the controller. Consequently there are
$k_0\geq1$ and $a>0$ with $\|e^{At}\|\leq k_0e^{-at}$ for all $t\geq0$,
uniformly on $\Omega$.
\end{assumption}
\begin{assumption}[Steady-state gain]
The steady-state gain $G:=-CA^{-1}B\in\R^{n\times n}$
satisfies $\sigma_{\min}(G)\geq g_0>0$ uniformly on $\Omega$.
\end{assumption}

%The plant order need not be known to the controller. If plants of %different orders are admitted, the uncertainty family is understood to %satisfy uniform exponential stability and uniform bounds on the matrix %quantities used in the analysis.

At equilibrium, $x=-A^{-1}Bv$ and $z=Gv$, so the map seen by the slow input
$v$ is the \emph{reduced map}
\begin{equation}
\hred(v):=h(Gv),\qquad \nabla\hred(v)=G^T\nabla h(Gv),\qquad
\nabla^2\hred(v)=G^T\nabla^2h(Gv)\,G .
\label{eq:hbar}
\end{equation}
Under (A6), $\hred$ inherits (A1)--(A4) from $h$: it is $C^2$, coercive,
its unique stationary point is $v^*:=G^{-1}z^*$ with $\hred(v^*)=y^*$, and,
since $\|Gv-z^*\|\geq g_0\|v-v^*\|$,
\begin{equation}
\|\nabla\hred(v)\|\geq g_0\,L_{g_0\bar\Delta}=:\bar L_{\bar\Delta}
\quad\text{whenever}\quad \|v-v^*\|\geq\bar\Delta/2 .
\label{eq:Lbar}
\end{equation}
Because the analysis of Section~\ref{sec:static} uses only the norm of the
gradient, the coordinate change $z=Gv$ does not affect the assumptions,
even though it changes the directional derivatives along the search
directions.

\begin{remark}[Assumption (A6) cannot be dropped]\label{rem:counter}
Assumption (A5) alone is not sufficient, as the following example shows; no claim is
made that (A6) is necessary in general. Let $A=-I_2$, $B=\operatorname{diag}(1,0)$,
$C=I_2$ and $h(z)=-z_1^2-(z_2-1)^2$, whose unique maximizer is $z^*=(0,1)$.
Then $\dot x_2=-x_2$ independently of the input, so $z_2(t)\to0$ and $z^*$
cannot be approached from any initial condition, although $A$ is Hurwitz.
Here $G=\operatorname{diag}(1,0)$ is singular.
\end{remark}
\end{newtext}

\subsection{Time scaling and implementation}

\begin{figure}[!t]
\centering
\includegraphics[width=\textwidth]{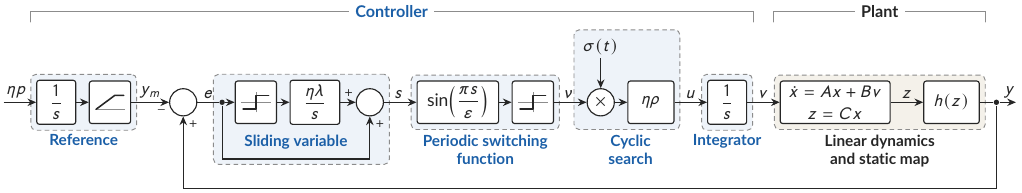}
\caption{Extremum seeking scheme for dynamic maps. The controller is that
of Figure~\ref{fig:block} with the physical-time parameters of
Table~\ref{tab:scaling}, so that the period of the cyclic search signal
$\sigma(t)$ is $T_s/\eta$. The plant consists of the unknown linear
dynamics \eqref{eq:dyn2}--\eqref{eq:dyn3} and the map \eqref{eq:dyn4}; the
integrator \eqref{eq:dyn1} belongs to the controller.}
\label{fig:block2}
\end{figure}

Let $\eta\in(0,1]$ and introduce the slow time $\vartheta:=\eta t$. Writing
$(\cdot)':=d/d\vartheta$, the system \eqref{eq:dyn1}--\eqref{eq:dyn4} with
$u=\eta u_s$ becomes
\begin{equation}
v'=u_s,\qquad \eta\,x'=Ax+Bv,\qquad z=Cx,\qquad y=h(z),
\label{eq:slow}
\end{equation}
which is the singularly perturbed form of the static problem
\eqref{eq:plant1}--\eqref{eq:plant2}, with $v$ in the role of $z$ and the
linear dynamics as fast parasitic dynamics \cite{KKO:1999}. The controller is
designed in slow time exactly as in Section~\ref{sec:controller}, with the
map $\hred$, and is implemented in physical time with the parameter
correspondence of Table~\ref{tab:scaling} (see also \cite{MED_2017,AOH:14}).
In physical time the implemented law is
\[
u=\eta\rho\,\sigma(t)\sgn\big(\sin[\pi s/\varepsilon]\big),\quad
s=e+\eta\lambda\!\int_0^t\!\sgn(e)\,d\tau,\quad
\dot y_m=\eta p\ \text{(saturated at $y_{\rm sat}$)},
\]
with $\sigma$ of period $T_s/\eta$. All controller time constants are
dilated by $1/\eta$: the closed loop is slowed down by the same factor,
which is the price paid for robustness to the unknown fast dynamics. The
scheme is shown in Figure~\ref{fig:block2}.

\begin{table}[ht]
\centering
\caption{Correspondence between the slow-time design and the physical-time
implementation.}
\label{tab:scaling}
\begin{tabular}{lcc}
\toprule
Parameter & Slow-time design ($\vartheta=\eta t$) & Physical-time implementation \\
\midrule
Modulation gain & $\rho$ & $\eta\rho$ \\
Reference slope & $p$ & $\eta p$ \\
Integral gain & $\lambda$ & $\eta\lambda$ \\
Search period & $T_s$ & $T_s/\eta$ \\
Switching parameter & $\varepsilon$ & $\varepsilon$ \\
Saturation level & $y_{\rm sat}$ & $y_{\rm sat}$ \\
\bottomrule
\end{tabular}
\end{table}

\begin{newtext}
\subsection{Reduced system and boundary layer}

In the singular case $\eta=0$, \eqref{eq:slow} reduces to $z=Gv$ and
\begin{equation}
y'=\nabla h(z)^T G\,u_s=\nabla\hred(v)^Tu_s,\qquad
k_{p_i}(v)=\nabla h(Gv)^TG\,a_i=\partial_i\hred(v),
\label{eq:reduced}
\end{equation}
so the reduced closed loop is the static loop of Section~\ref{sec:static}
for the map $\hred$; note the minus sign contained in $G=-CA^{-1}B$. For
$\eta>0$, define the boundary-layer variable $w:=x+A^{-1}Bv$.

\begin{lemma}[Boundary layer]\label{lem:bl}
Under (A5), along \eqref{eq:slow} with $\|u_s\|\leq\rho$,
\begin{equation}
z=Gv+Cw,\qquad
\|w(\vartheta)\|\leq k_0e^{-a\vartheta/\eta}\|w(0)\|+\frac{k_0}{a}\|A^{-1}B\|\rho\,\eta .
\label{eq:bl}
\end{equation}
In particular,
$\|w(\vartheta)\|\leq 2(k_0/a)\|A^{-1}B\|\rho\eta$ for $\vartheta\geq\vartheta_w:=(\eta/a)\ln\max\{1,a\|w(0)\|/(\|A^{-1}B\|\rho\eta)\}$.
\end{lemma}

\begin{proof}
Recall that $z=Cx=C(w-A^{-1}Bv)=Gv+Cw$. Differentiating $w$ and using \eqref{eq:slow},
$\eta w'=Aw+\eta A^{-1}Bu_s$, whose solution
$w(\vartheta)=e^{A\vartheta/\eta}w(0)+\int_0^\vartheta e^{A(\vartheta-r)/\eta}A^{-1}Bu_s(r)\,dr$
satisfies \eqref{eq:bl} because
$\int_0^\vartheta k_0e^{-a(\vartheta-r)/\eta}dr\leq k_0\eta/a$. The last claim
follows from $k_0e^{-a\vartheta_w/\eta}\|w(0)\|\leq(k_0/a)\|A^{-1}B\|\rho\eta$.
\end{proof}

Consequently, the measured output is the reduced output plus a perturbation:
\begin{equation}
y=\hred(v)+d,\qquad d:=h(Gv+Cw)-h(Gv),\qquad |d|\leq L_z\|C\|\,\|w\|,
\label{eq:d}
\end{equation}
where $L_z$ is fixed a priori as follows. Let $x(0)$ and $v(0)$ belong to
compact sets $\mathcal{X}_0$ and $\mathcal{V}_0$, let $w_0$ be the
maximum of $\|x(0)+A^{-1}Bv(0)\|$ over these sets and over $\Omega$, and
let
\[
b_*:=\max_{\Omega}\|A^{-1}B\|,\qquad c_*:=\max_{\Omega}\|C\|,\qquad
\bar w:=k_0w_0+\frac{k_0}{a}\,b_*\,\rho ,
\]
so that $\bar w$ bounds $\|w(\vartheta)\|$ for all $\vartheta\geq0$, all
$\eta\in(0,1]$ and all plants in $\Omega$ by \eqref{eq:bl}. With the
compact set $\bar\K$ defined before Theorem~\ref{thm:dynamic} (its
definition involves neither $L_z$ nor $\eta$), set
\[
L_z:=\max\big\{\|\nabla h(Gv+\xi)\|:\ v\in\bar\K,\ \|\xi\|\leq c_*\bar w,\ (A,B,C)\in\Omega\big\},
\]
which is finite by the compactness of $\Omega$ and (A6), and independent of
$\eta$. Then $|d|\leq L_zc_*\|w\|$ holds as long as $v\in\bar\K$. Moreover,
as in Lemma~\ref{lem:bl}, $\|w(\vartheta)\|\leq2(k_0/a)b_*\rho\eta$ for
$\vartheta\geq\bar\vartheta_w:=(\eta/a)\ln\max\{1,a w_0/(b_*\rho\eta)\}$,
uniformly in the initial conditions and in $\Omega$, and
\begin{equation}
\bar\vartheta_w\leq\vartheta_w^*:=\frac{w_0}{e\,b_*\,\rho}\qquad\text{for all }\eta>0,
\label{eq:thetastar}
\end{equation}
since $\eta\ln(k/\eta)\leq k/e$ for every $k>0$. For
$\vartheta\geq\bar\vartheta_w$ and $v\in\bar\K$,
\begin{equation}
|d(\vartheta)|\leq\bar d:=\frac{2k_0}{a}L_z\,c_*\,b_*\,\rho\,\eta=\mathcal{O}(\eta).
\label{eq:dbar}
\end{equation}
Crucially, $v$ responds to $u_s$ without delay; only the measurement of
$\hred(v)$ is perturbed. In slow time, the sliding variable is
$s=\bar s+d$ with $\bar s:=\hred(v)-y_m-\lambda\vartheta+\text{const}$ (once
$e<0$), so the closed loop has exactly the structure of
Lemma~\ref{lem:loss}, with the switching argument perturbed by $d$. Because
$u=\dot v$ does not appear in $\dot y$ when $\eta>0$, exact sliding cannot
be inferred from the reduced system; the perturbation $d$ produces a
practical sliding mode instead.

\subsection{Practical sliding and global convergence}

\begin{proposition}[Practical sliding]\label{prop:practical}
Let (A5)--(A6) hold and consider \eqref{eq:slow} with the slow-time
controller of Section~\ref{sec:controller} applied to $\hred$, with
$y_{\rm sat}>y^*+\bar d$ if $y_m$ is saturated and $\bar d\leq\varepsilon/8$.
Let $[\vartheta_a,\vartheta_b]$ lie within one directional search $i$,
after the boundary-layer transient and the reference transient, so that
$e<0$, $c=\lambda+y_m'$ is constant and $|d(\vartheta)|\leq\bar d$
throughout the interval. Suppose that
$\rho|\partial_i\hred(v)|\geq c+\beta$ there, with $\beta>0$. Then
$\dist(s(\vartheta),\varepsilon\Z)\leq2\bar d$ for all $\vartheta$ in
$[\vartheta_a,\vartheta_b]$ outside a set of measure at most
$2\varepsilon/\beta$, and
$\hred(v(\vartheta))-\hred(v(\vartheta_a))\geq c(\vartheta-\vartheta_a)-2\varepsilon$.
\end{proposition}

The proof is given in Appendix~\ref{app:loss} together with that of
Lemma~\ref{lem:loss}(a). Proposition~\ref{prop:practical} replaces the claim
of exact sliding for $\eta>0$ made in the preliminary version
\cite{AOH:24}: the sliding variable remains in an $\mathcal{O}(\eta)$
band around the switching levels, $r(\eta,\varepsilon)=2\bar d$.

Let $\bar T_1$ be the saturation time (or $\max\{0,(y^*+1-y_{m0})/p\}$
without saturation), increased to $\vartheta_w^*$ from
\eqref{eq:thetastar} if necessary; it depends neither on $L_z$ nor on
$\eta$. Define $\bar h_{\min}$,
$\bar\K$ and $\bar M:=\max_{\bar\K}\|\nabla^2\hred\|$, with the extrema taken
also over $\Omega$, as in \eqref{eq:K} with
$h$, $\Delta$, $\mathcal{Z}_0$, $T_1$ replaced by $\hred$, $\bar\Delta$,
$\mathcal{V}_0$, $\bar T_1$; let $\bar\D_{\bar\Delta}:=\{v:\|v-v^*\|<\bar\Delta/2\}$, let
$\rho$ be given by \eqref{eq:rho} with $L_\Delta$ replaced by
$\bar L_{\bar\Delta}$ from \eqref{eq:Lbar}, and
$\bar\ell:=\ell(\varepsilon,\bar d,T_s/n)$ from \eqref{eq:ell}.

\begin{theorem}[Dynamic maps]\label{thm:dynamic}
Let (A1)--(A6) hold. Suppose that (C1)--(C4) of Theorem~\ref{thm:static}
hold with $L_\Delta$, $M_H$, $\ell_0$ replaced by $\bar L_{\bar\Delta}$,
$\bar M$, $\bar\ell$, and that
\begin{equation}
\text{(C5)}\qquad \bar d\leq\varepsilon/8,\qquad y_{\rm sat}>y^*+\bar d\ \ \text{(if saturated)}.
\label{eq:C5}
\end{equation}
Then, for every $v(0)\in\mathcal{V}_0$, every $x(0)\in\mathcal{X}_0$ and every
Filippov solution of \eqref{eq:dyn1}--\eqref{eq:dyn4} with the controller
of Table~\ref{tab:scaling}: (i) $v(\vartheta)\in\bar\K$ for all $\vartheta\geq 0$, and the signals $v$,
$x$, $z$, $y$ and $u$ are bounded; if the reference is saturated, $y_m$ and
$e$ are also bounded; the unwrapped sliding variable and its integral
component need not be bounded, but the switching law can be implemented with
the wrapped phase of Remark~\ref{rem:wrap}; (ii)
$\bar\D_{\bar\Delta}$ is reached in finite slow time $\bar\vartheta_0$, i.e.,
in physical time $\bar\vartheta_0/\eta$; (iii) for all
$\vartheta\geq\bar\vartheta_0$,
\begin{equation}
y^*-y\leq\frac{\bar M\bar\Delta^2}{8}+2n\,\bar\ell+\bar d .
\label{eq:ultimate-dyn}
\end{equation}
Since $\bar d=\mathcal{O}(\eta)$ and $\bar\ell\to\ell_0$ as $\eta\to0$ with
$\varepsilon$ fixed, for every $\varepsilon$ satisfying the static
conditions with strict inequalities there is $\eta^*(\varepsilon)>0$ such
that (C1)--(C5) hold for all $\eta\in(0,\eta^*]$.
\end{theorem}

\begin{proof}
Work in slow time. By Lemma~\ref{lem:bl}, $\|w\|\leq\bar w$, and
$|d|\leq\bar d$ for $\vartheta\geq\bar\vartheta_w$ as long as $v\in\bar\K$;
as in Step~2 of the proof of Theorem~\ref{thm:static}, the estimates below
are applied up to the first time at which $v$ would leave $\bar\K$, and they
show that there is no such time. Further,
$\|v(\vartheta)-v(0)\|\leq\rho\vartheta$ since $\|v'\|\leq\rho$. By (C4),
$\varepsilon<1/16$, so $\bar d<1$ by (C5). For $\vartheta\geq\bar T_1$,
$y\leq\hred(v)+\bar d\leq y^*+\bar d<y_m$, so $e<0$ and, exactly as in
\eqref{eq:identity},
\[
\hred(v(\vartheta))-\hred(v(\vartheta'))=\bar s(\vartheta)-\bar s(\vartheta')+c\,(\vartheta-\vartheta'),
\]
with $c$ constant in $[\lambda,p+\lambda]$. On each directional search the
closed loop is of the form of Lemma~\ref{lem:loss} for the map $\hred$, with
perturbation $d$, $|d|\leq\bar d\leq\varepsilon/8$ by (C5); (C2) gives the
second condition in \eqref{eq:lem-cond}. Hence Lemma~\ref{lem:loss}(b)
bounds the decrease of $\hred(v)$ in every sub-interval by $\bar\ell$, and
Lemma~\ref{lem:loss}(a) (or Proposition~\ref{prop:practical}) gives the
gain $\lambda T_s/n-2\varepsilon$ in the dominant direction of each cycle that
starts outside $\bar\D_{\bar\Delta}$, by \eqref{eq:Lbar} and (C1). Steps~1--4 of the
proof of Theorem~\ref{thm:static} then apply verbatim to $Y_\kappa\!:=\!\hred(v(\vartheta_\kappa))$,
giving (i)--(ii) and $y^*\!-\!\hred(v(\vartheta))\!\leq\!\bar M\bar\Delta^2/8\!+\!2n\bar\ell$ for
$\vartheta\!\geq\!\bar\vartheta_0$. Finally $y\!=\!\hred(v)\!+\!d\!\geq\!\hred(v)\!-\!\bar d$. Boundedness of
$x\!=\!w\!-\!A^{-1}Bv$ follows from that of $w$ and $v$. The last statement
follows from \eqref{eq:dbar} and the continuity of \eqref{eq:ell} in $\bar d$.
\end{proof}

\begin{remark}[Joint dependence on $\eta$ and $\varepsilon$]\label{rem:eta}
Substituting \eqref{eq:ell} into \eqref{eq:ultimate-dyn} gives
\begin{equation}
y^*-y\leq\frac{\bar M\bar\Delta^2}{8}+2n\,\ell_0+(8n+1)\,\bar d
+\frac{12(p+\lambda)T_s}{\varepsilon}\,\bar d ,
\label{eq:ultimate-expanded}
\end{equation}
where $\ell_0$ is given by \eqref{eq:ell0} with the constants of the reduced
map. Since $\bar d=\mathcal{O}(\eta)$, for fixed design parameters
\[
y^*-y=\mathcal{O}\Big(\bar\Delta^2+\varepsilon+\eta+\frac{\eta\,T_s}{\varepsilon}\Big).
\]
The perturbation thus enters $\bar\ell$ through
$4\bar d\,(1+3(p+\lambda)T_s/(2n\varepsilon))$, so the time-scale
separation must satisfy $\eta\ll\varepsilon$ (more precisely,
$\rho\,\eta\,L_zc_*b_*k_0/a\ll\varepsilon$). Physically, the
fast dynamics delay the effect of each switching on the measured output; the
delay must be short compared with the time the sliding variable needs to
cross a band of width $\varepsilon$. The bound \eqref{eq:ultimate-dyn}
replaces the order $\mathcal{O}(\sqrt\eta+\varepsilon)$ stated in the
preliminary version \cite{AOH:24}, which was not proved for this class of
discontinuous controllers. Since $\rho$, $L_z$ and $\|A^{-1}B\|$ enter
$\bar d$, the admissible $\eta$ decreases when the gradient of the map is
large in the region visited by the trajectory, as illustrated in
Section~\ref{sec:sim-dyn}.
\end{remark}
\end{newtext}

%=============================================================================
\section{Numerical results}
\label{sec:sim}
%=============================================================================

All simulations use a forward-Euler discretization with a fixed step small
enough to resolve the switching levels (at least 30 steps for $s$ to cross a
band of width $\varepsilon$); for dynamic maps, the linear subsystem is
integrated exactly over each step. The settling time $t_\delta$ is the first time after which
$|y-y^*|\leq\delta$ permanently. The controller parameters of all examples
are collected in Table~\ref{tab:params}.

\begin{table}[!t]
\centering
\caption{Controller parameters of the examples. In every case
$\rho=(p+\lambda)/L+\gamma$. For the dynamic maps, the values are those of
the slow-time design; the implementation follows Table~\ref{tab:scaling}
with $\eta=2\times10^{-3}$ unless stated otherwise.}
\label{tab:params}
\begin{tabular}{lcccc}
\toprule
 & Map \eqref{eq:rosen} & Map \eqref{eq:rosen3} & $h=-(z_1^2+z_2^2)$ & Dynamic maps \\
 & (Section~\ref{sec:sim-static}) & ($n=3$) & (conditions (C1)--(C4)) & (Section~\ref{sec:sim-dyn}) \\
\midrule
Reference slope $p$ & $0.5$ & $0.5$ & $0.5$ & $0.5$ \\
Integral gain $\lambda$ & $5$ & $5$ & $2$ & $1$ \\
$\gamma$ & $0.1$ & $0.1$ & $0.1$ & $0.1$ \\
$L$ & $0.6$ & $0.6$ & $0.354$ & $0.4$ \\
Modulation gain $\rho$ & $9.27$ & $9.27$ & $7.17$ & $3.85$ \\
Switching parameter $\varepsilon$ & $0.02$ & $0.02$ & $2.5\times10^{-4}$ & $0.05$ \\
Search period $T_s$ & $0.5$~s & $0.75$~s & $0.024$~s & $1$ \\
Initial reference $y_{m0}$ & $-2$ & $-4$ & $0$ & $-5.5$ \\
Saturation level $y_{\rm sat}$ & $0.5$ & $0.5$ & none & $2.5$ \\
Optimal value $y^*$ & $0$ & $0$ & $0$ & $2$ \\
Initial condition $z(0)$ & $(-1.5,1.5)$ & $(-1,1.5,-1)$ & $(2,-1.5)$ & $(2,-1)$ \\
\bottomrule
\end{tabular}
\end{table}

\subsection{Static map: Rosenbrock-type function}
\label{sec:sim-static}

Consider \eqref{eq:plant1}--\eqref{eq:plant2} with
\begin{equation}
y=h(z)=-\big(z_1^2+(z_2-z_1^2)^2\big),
\label{eq:rosen}
\end{equation}
the negative of the Rosenbrock function $(a-z_1)^2+b(z_2-z_1^2)^2$
\cite{R:60} with $a=0$, $b=1$. 

Its unique stationary point is
$z^*=(0,0)$, with $y^*=0$; it is coercive, and $\|\nabla h\|$ is bounded
away from zero outside every neighborhood of $z^*$ (a small gradient forces
$z_2-z_1^2$, and then $z_1$, to be small), so (A1)--(A4) hold; numerically,
$L_\Delta\approx0.60$ for $\Delta=1$. It is not concave, its Hessian is
unbounded, so Theorem~\ref{thm:static} applies semi-globally, and its
restrictions to the $z_1$-axis have several extrema (Section~\ref{sec:problem}).
The parameters are $p=0.5$, $\lambda=5$, $\gamma=0.1$, $\varepsilon=0.02$,
$T_s=0.5$~s, $y_{m0}=-2$, $y_{\rm sat}=0.5>y^*$, and the gain
is $\rho=(p+\lambda)/L+\gamma\approx9.27$ with $L=0.6$, i.e., sliding is
enforced whenever the active directional derivative exceeds $0.6$ in
magnitude. The initial condition is $z(0)=(-1.5,1.5)$.

These values were tuned by simulation and are far from the sufficient
conditions of Theorem~\ref{thm:static}. For $\Delta=1$, \eqref{eq:rho}
gives $\rho\approx26$ instead of $9.27$. Even with the gain used and with
$M_H$ replaced by the Hessian norm at $z(0)$ alone ($\approx24.6$; on the
set $\K$ it is much larger), (C1) requires $T_s\leq9\times10^{-4}$~s, about
$500$ times smaller than the value used, and (C2) requires
$\varepsilon\leq7\times10^{-4}$, about $30$ times smaller. The example
therefore illustrates the behavior of the algorithm on a nonconcave map
with directional extrema, but not the theorem's conditions; an example that
satisfies them is given at the end of this subsection.

\begin{figure}[!t]
\centering
\includegraphics[width=\textwidth]{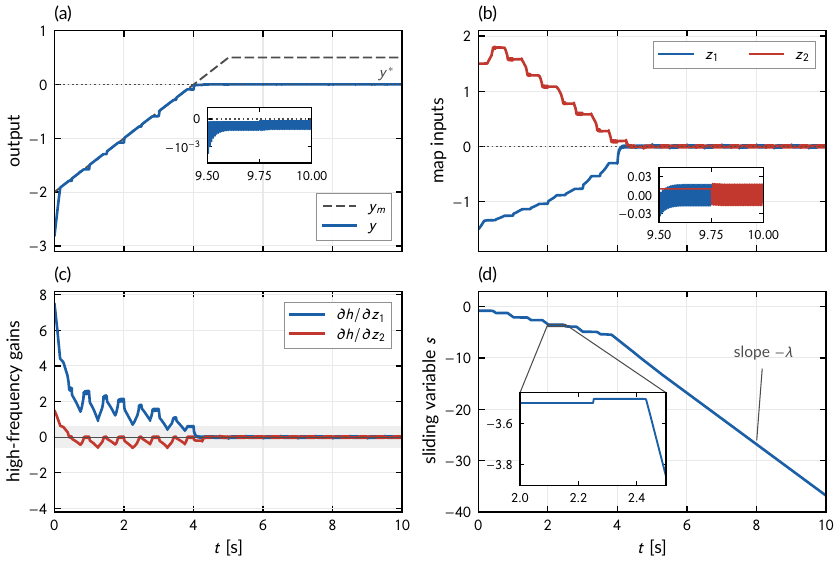}
\caption{Static map \eqref{eq:rosen}, $z(0)=(-1.5,1.5)$. (a) Output $y$ and
reference $y_m$, which saturates at $t=5$~s; the inset shows the last search
cycle. (b) Inputs $z_1$ and $z_2$; the inset shows the last search cycle.
(c) High-frequency gains $\partial h/\partial z_i$ along the trajectory; a
sliding mode requires the gain of the active direction to be outside the
shaded band $|k_{p_i}|\leq(p+\lambda)/\rho$. (d) Sliding variable $s$,
which decreases linearly once controllability is lost near the optimum (it
can be wrapped, Remark~\ref{rem:wrap}); the inset shows one search cycle.}
\label{fig:static}
\end{figure}

\paragraph{Closed-loop response} Figure~\ref{fig:static} shows the
response. The output first
catches up with the reference at rate $p+\lambda$, then tracks it in
sliding mode, with short interruptions when a directional extremum is met,
and reaches $|y-y^*|\leq0.05$ at $t_{0.05}=4.0$~s and $|y-y^*|\leq0.01$ at
$t_{0.01}=4.3$~s. For $t\geq7$~s, $y^*-y\leq1.3\times10^{-3}$ and
$\|z-z^*\|\leq0.036$. After convergence, controllability is lost in both
directions and $s$ decreases at rate $\lambda$ (panel (d)), as predicted by
\eqref{eq:identity}; the saturation of $y_m$ at $t=5$~s does not stop the
search. Over the whole run, the largest decrease of $y$ within a single
directional search was $1.0\times10^{-2}$ ($7.2\times10^{-3}$ after
$T_0=4$~s), in agreement with Lemma~\ref{lem:loss}(b).

Panel (c) shows the high-frequency gains $k_{p_i}=\partial h/\partial z_i$
along the trajectory, which the controller does not know. By
\eqref{eq:sdot}, a sliding mode can be maintained only while the gain of
the active direction satisfies $|k_{p_i}|>(p+\lambda)/\rho\approx0.59$,
i.e., outside the shaded band. The gain $k_{p_1}$ varies between $7.5$ and
zero, and $k_{p_2}$ returns to zero in every search cycle, because the
search along $z_2$ reaches the directional maximum $z_2=z_1^2$ and then
oscillates around it until the direction changes. Up to $t_{0.05}$, the
gain of the active direction is outside the band during only $47\%$ of the
time. The output nevertheless follows the reference: the progress made
along the controllable direction of each cycle is not undone while the
other direction is active (Lemma~\ref{lem:loss}(b)), which is the mechanism
behind the cycle-wise proof of Theorem~\ref{thm:static}.

\begin{figure}[!t]
\centering
\includegraphics[width=\textwidth]{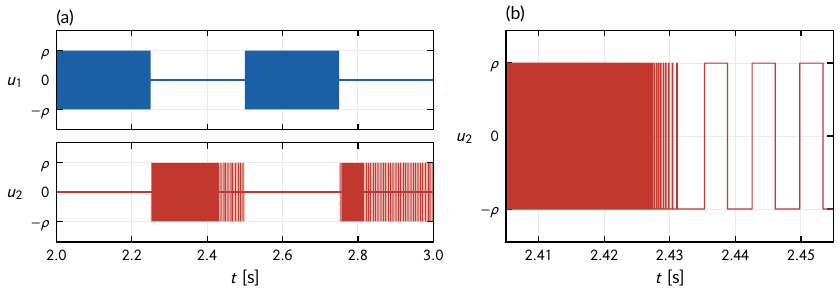}
\caption{Control signals for the run of Figure~\ref{fig:static}. (a) $u_1$
and $u_2$ over two search cycles; the switching between $\pm\rho$ is too
fast to be resolved at this scale and appears as a band. (b) Detail of
$u_2$ at the end of its sub-interval: the fast switching of the sliding
mode is followed by periodic switching with half-period
$\varepsilon/(p+\lambda)$ once the directional maximum is reached.}
\label{fig:control}
\end{figure}

Figure~\ref{fig:control} shows the control signals. The active input
alternates every $T_s/2=0.25$~s. While the active gain is outside the band,
the control switches at the high frequency of the sliding mode; once the
directional maximum is reached, $\dot s\approx-(p+\lambda)$ by
\eqref{eq:sdot}, the sliding variable drifts through the levels and the
control switches periodically every $\varepsilon/(p+\lambda)\approx3.6$~ms,
which keeps the input oscillating around the directional maximum
(panel (b)).

\begin{figure}[!t]
\centering
\includegraphics[width=\textwidth]{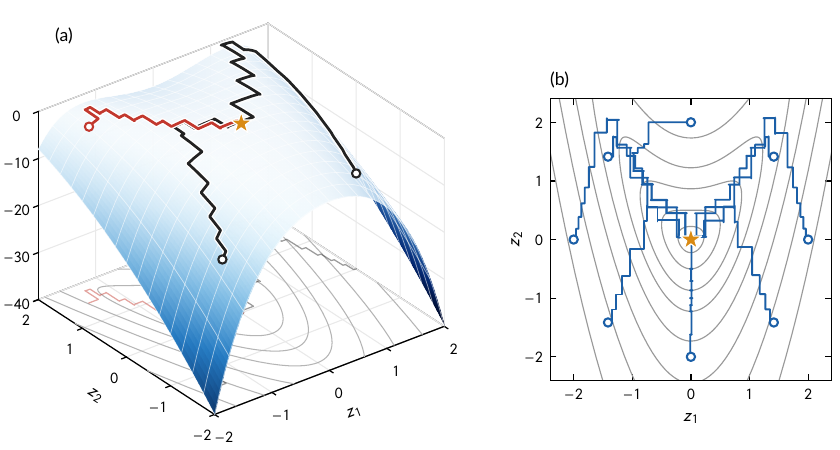}
\caption{Static map \eqref{eq:rosen}. (a) Surface $y=h(z)$ and the
trajectories $(z(t),y(t))$ from $z(0)=(-1.5,1.5)$ (red), $(2,0)$ and
$(-1.41,-1.41)$ (black); their projections and some level curves are drawn
on the floor of the box. (b) Level curves of $h$ and the trajectories of
$z$ from eight initial conditions on the circle $\|z(0)\|=2$. Circles mark
the initial conditions and the star marks $z^*$.}
\label{fig:surface}
\end{figure}

\paragraph{Initial conditions} Figure~\ref{fig:surface}(a) shows the
surface $y=h(z)$ with the trajectories $(z(t),y(t))$ from three initial
conditions, which climb the curved ridge of the map, and
Figure~\ref{fig:surface}(b) shows the trajectories from eight initial
conditions on the circle $\|z(0)\|=2$ over the level curves; all converge,
with $t_{0.01}$ between $4.0$ and $5.5$~s. The staircase shape of the
trajectories reflects the cyclic search.

\begin{figure}[!t]
\centering
\includegraphics[width=\textwidth]{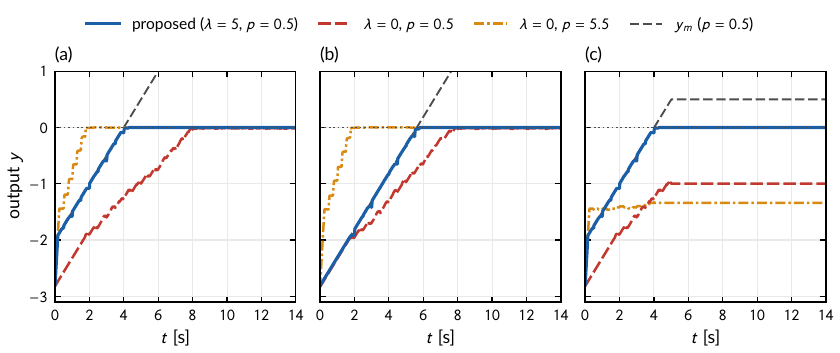}
\caption{Proposed controller and two baselines with the sliding variable of
\cite{SO:18} ($\lambda=0$), with identical $\rho$, $\varepsilon$ and $T_s$:
(a) $y_{m0}=-2$, no saturation; (b) $y_{m0}=y(0)$, no saturation; (c)
$y_{m0}=-2$, $y_m$ saturated at $0.5$. The gray dashed line is the
reference with slope $p=0.5$.}
\label{fig:comparison}
\end{figure}

\paragraph{Comparison with \cite{SO:18}} The sliding variable of
\cite{SO:18} corresponds to $\lambda=0$ in \eqref{eq:s}. All runs use the
same $\rho$, $\varepsilon$, $T_s$ and initial condition. Since \eqref{eq:rho}
ties $\rho$ to the sum $p+\lambda$, two baselines with $\lambda=0$ are
considered: one with the same reference slope, $p=0.5$, and one with the
same budget, $p=5.5$ (the value of $p+\lambda$ of the proposed controller), which is the fastest reference that the gain
admits (Figure~\ref{fig:comparison} and Table~\ref{tab:comparison}). 
Without saturation, the fastest scheme is the baseline with $\lambda=0$ and
$p=5.5$, which reaches $|y-y^*|\leq0.05$ at $1.8$~s with the same residual
as the proposed controller: the integral action gives no speed advantage.
For the same reference slope, the proposed controller is faster ($4.0$~s
against $7.8$~s) and has a residual one order of magnitude smaller, because
with $\lambda=0$ the tracking error left at each change of direction is
never removed; this also holds with zero initial error, case (b). The
qualitative difference appears with a saturated reference, case (c): the
proposed controller is unaffected, whereas both baselines stop short of the
optimum when $y_m$ saturates, at $y\approx-1.0$ and $y\approx-1.3$
(Remark~\ref{rem:SO18}). The slower response of the proposed controller for
a given $\rho$ is thus the price of a bounded reference.

\begin{table}[!t]
\centering
\caption{Comparison for the map \eqref{eq:rosen} with identical $\rho$,
$\varepsilon$, $T_s$ and $z(0)$: settling time $t_{0.05}$ and largest
optimality gap for $t\geq10$~s. A dash indicates that the optimum is not reached.}
\label{tab:comparison}
\begin{tabular}{lcccccc}
\toprule
 & \multicolumn{2}{c}{(a) $y_{m0}=-2$} & \multicolumn{2}{c}{(b) $y_{m0}=y(0)$} & \multicolumn{2}{c}{(c) saturated at $0.5$}\\
 & $t_{0.05}$ [s] & gap & $t_{0.05}$ [s] & gap & $t_{0.05}$ [s] & gap\\
\midrule
Proposed ($\lambda=5$, $p=0.5$) & $4.0$ & $1.8\times10^{-3}$ & $5.5$ & $1.8\times10^{-3}$ & $4.0$ & $1.3\times10^{-3}$\\
$\lambda=0$, $p=0.5$ & $7.8$ & $2.3\times10^{-2}$ & $7.8$ & $2.5\times10^{-2}$ & -- & $1.0$\\
$\lambda=0$, $p=5.5$ & $1.8$ & $1.8\times10^{-3}$ & $1.8$ & $1.7\times10^{-3}$ & -- & $1.3$\\
\bottomrule
\end{tabular}
\end{table}

\begin{figure}[!t]
\centering
\includegraphics[width=\textwidth]{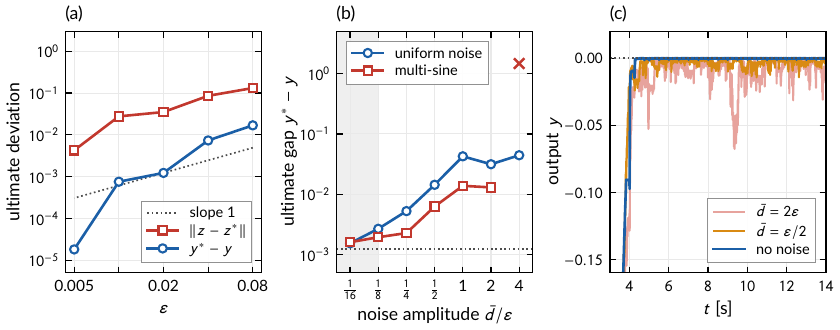}
\caption{Sensitivity for the map \eqref{eq:rosen}, all other parameters
unchanged. (a) Ultimate optimality gap and distance to the optimizer as
functions of $\varepsilon$; the dotted line has slope one. (b) Ultimate
optimality gap as a function of the amplitude $\bar d$ of the measurement
disturbance, for uniformly distributed noise and for a sum of sinusoids;
the shaded region indicates the amplitude restriction $\bar d\leq\varepsilon/8$ in Lemma~\ref{lem:loss}, the dotted line is the noise-free value, and the
cross marks a run that does not converge. (c) Output near the optimum
without noise and with uniform noise of two amplitudes.}
\label{fig:sens}
\end{figure}

\paragraph{Switching parameter and measurement noise}
Figure~\ref{fig:sens}(a) shows the ultimate deviations (maximum over
$t\geq8$~s) for
$\varepsilon\in\{0.005,0.01,0.02,0.04,0.08\}$, with all other parameters
unchanged. The optimality gap decreases from $1.7\times10^{-2}$ to
$1.8\times10^{-5}$ and $\|z-z^*\|$ from $0.13$ to $4.3\times10^{-3}$, at
least as fast as $\varepsilon$, which is consistent with the
$\mathcal{O}(\varepsilon)$ residual of Remark~\ref{rem:scaling}.

To assess the effect of measurement noise, the controller was fed with
$y+d$ instead of $y$, with $|d|\leq\bar d$ and two kinds of disturbance:
noise uniformly distributed in $[-\bar d,\bar d]$ and redrawn every
$1$~ms, and a continuous sum of three sinusoids of $37$, $113$ and
$271$~Hz. Lemma~\ref{lem:loss} covers continuous perturbations with
$\bar d\leq\varepsilon/8$. The piecewise-constant random disturbance is included as an additional numerical robustness test beyond the continuity assumption of Lemma \ref{lem:loss}, whereas the sinusoidal disturbance satisfies that assumption. Figure~\ref{fig:sens}(b) shows the ultimate
optimality gap (maximum over $t\geq10$~s) as a function of
$\bar d/\varepsilon$. For $\bar d\leq\varepsilon/8$ the gap is at most
$2.7\times10^{-3}$, about twice the noise-free value of
$1.3\times10^{-3}$. The degradation is gradual well beyond the range
covered by the lemma: for $\bar d=2\varepsilon$ the gap is
$3.1\times10^{-2}$ with the uniform noise and $1.3\times10^{-2}$ with the
sinusoids, and the output still converges, with $t_{0.05}$ between $3.9$
and $4.0$~s for $\bar d\leq\varepsilon/2$ and up to $9.5$~s for
$\bar d=2\varepsilon$ (Figure~\ref{fig:sens}(c)). For $\bar d=4\varepsilon$
the search stalls far from the optimum with the sinusoidal disturbance. In
this example the switching parameter must therefore be at least of the
order of the noise amplitude, and a larger noise level has to be
accommodated by a larger $\varepsilon$, at the price of a larger residual.

\begin{figure}[!t]
\centering
\includegraphics[width=\textwidth]{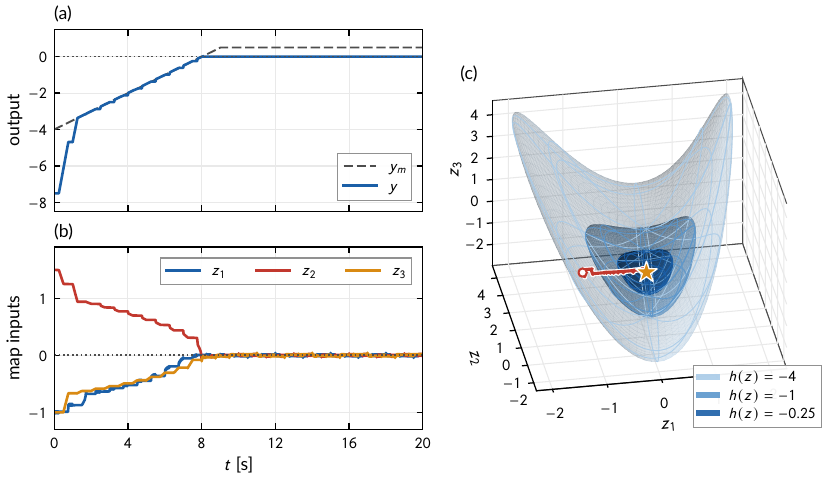}
\caption{Three-input map \eqref{eq:rosen3}, $z(0)=(-1,1.5,-1)$. (a) Output
and reference. (b) Inputs. (c) Trajectory of $z$ in $\R^3$ and the level
surfaces $h(z)=-4$, $-1$ and $-0.25$; the circle marks $z(0)$ and the star
marks $z^*$.}
\label{fig:three}
\end{figure}

\paragraph{Number of inputs} Figure~\ref{fig:three} shows the three-input map
\begin{equation}
h(z)=-\big(z_1^2+(z_2-z_1^2)^2+(z_3-z_2)^2\big),
\label{eq:rosen3}
\end{equation}
which is nonconcave, coercive, has the unique stationary point $z^*=0$
with $y^*=0$, and whose gradient is bounded away from zero outside every
neighborhood of $z^*$, so (A1)--(A4) hold. (This last property is not
automatic: replacing the last term by $(z_3-z_2^2)^2$ gives a map whose
gradient vanishes at infinity along a curve.) For
$z(0)=(-1,1.5,-1)$, $T_s=0.75$~s, $y_{m0}=-4$ and the other parameters as
above, the output reaches $|y-y^*|\leq0.01$ at $t=8.0$~s and remains within
$2.9\times10^{-3}$ of the optimum.

\paragraph{An example that satisfies the conditions of Theorem~\ref{thm:static}}
For $h(z)=-(z_1^2+z_2^2)$, $\|\nabla^2h\|=2=:M_H$ on $\R^2$, so the result
is global, and $\|\nabla h(z)\|=2\|z\|$ gives $L_\Delta=\Delta$. With
$\Delta=1$, $p=0.5$, $\lambda=2$ and $\gamma=0.1$, \eqref{eq:rho} gives
$\rho=7.17$. Condition (C1) requires $T_s\leq0.0247$, and $T_s=0.024$~s is
used; (C2) requires $\varepsilon\leq2.4\times10^{-3}$, and
$\varepsilon=2.5\times10^{-4}$ is used, for which $\ell_0=1.03\times10^{-2}$,
(C3) reads $1.08\times10^{-2}\leq1.2\times10^{-2}$ and (C4) reads
$0.041<1$. The reference is not saturated and $y_{m0}=0$. Table~\ref{tab:verified}
compares the guarantees of the theorem with a simulation from
$z(0)=(2,-1.5)$. All of them hold, with large margins except for the gain
per cycle; the margins show how conservative the worst-case constants are,
in particular the entrance-time bound, which is driven by $h_{\min}$ in
\eqref{eq:K}.

\begin{table}[!t]
\centering
\caption{Guarantees of Theorem~\ref{thm:static} and simulated values for
$h(z)=-(z_1^2+z_2^2)$ with parameters satisfying (C1)--(C4).}
\label{tab:verified}
\begin{tabular}{lcc}
\toprule
Quantity & Guaranteed & Simulated \\
\midrule
Gain of $y$ per cycle outside $\D_\Delta$ & $\geq\lambda T_s/(2n)=1.2\times10^{-2}$ & $\geq3.0\times10^{-2}$ \\
Decrease of $y$ within a directional search & $\leq\ell_0=1.0\times10^{-2}$ & $\leq2.7\times10^{-5}$ \\
Entrance time into $\D_\Delta$ & $\leq187$~s & $3.0$~s \\
Optimality gap after entrance & $\leq0.29$ & $\leq0.22$ \\
Optimality gap for $t\geq5$~s & $\leq0.29$ & $5\times10^{-7}$ \\
\bottomrule
\end{tabular}
\end{table}

\subsection{Dynamic maps of different relative degree}
\label{sec:sim-dyn}

To illustrate that neither the order nor the relative degree of the linear
dynamics is used, the same controller is applied to three plants
\eqref{eq:dyn2}--\eqref{eq:dyn4} that share the steady-state gain and the
map,
\[
G=\begin{bmatrix}1&0.5\\-0.5&1\end{bmatrix},\qquad
y=h(z)=2-\big(z_1^2+z_2^2-2q\,z_1z_2\big),\quad q=0.5 ,
\]
but differ in the transfer matrix from $v$ to $z$:
\begin{equation}
\Sigma_1:\ \frac{1}{s+1}\,G,\qquad
\Sigma_2:\ \frac{4}{s^2+2s+4}\,G,\qquad
\Sigma_3:\ \frac{8}{(s+2)^3}\,G,
\label{eq:plants}
\end{equation}
of orders $n_x=2$, $4$ and $6$ and relative degrees one, two and three.
The set $\Omega$ of (A5) consists of these three plants. The map has
Hessian $\nabla^2h=\begin{bmatrix}-2&2q\\2q&-2\end{bmatrix}$,
which is negative definite for $|q|<1$, so $h$ is strictly concave with
$z^*=(0,0)$ and $y^*=2$; its Hessian is bounded, so the result is global.
All plants are Hurwitz and the singular values of $G$ are both $1.12$, so
(A5)--(A6) hold. The slow-time design uses $p=0.5$, $\lambda=1$,
$\gamma=0.1$, $L=0.4$ ($\rho=3.85$), $\varepsilon=0.05$, $T_s=1$,
$y_{m0}=-5.5$ and $y_{\rm sat}=2.5$; it is implemented in physical time
according to Table~\ref{tab:scaling} with $\eta=2\times10^{-3}$. Each plant
starts at the equilibrium that corresponds to $z(0)=(2,-1)$, i.e., the
controller integrator is initialized at $v(0)=G^{-1}z(0)$, where $y(0)=-5$. The time constants of the plants are of
the order of one time unit, and all times below are expressed in that
unit.

As in the first static example, these values were tuned by simulation and do
not satisfy the sufficient conditions of Theorem~\ref{thm:dynamic}. With
$L_z\geq\|\nabla h(z(0))\|\approx6.4$ and constants that are uniform over
the three plants, as required by (A5) and \eqref{eq:dbar} ($a=0.5$,
$k_0=1.67$, $b_*=1.94$, $c_*=1$), \eqref{eq:dbar} gives
$\bar d\geq319\,\eta$, whereas (C5) requires
$\bar d\leq\varepsilon/8=6.3\times10^{-3}$: the condition would require
$\eta\leq2.0\times10^{-5}$, about $100$ times smaller than the value used.
(With the constants of each plant taken separately, the factors are
$110$, $184$ and $135$ for $\Sigma_1$, $\Sigma_2$ and $\Sigma_3$.)
%
%With
%$L_z\geq\|\nabla h(z(0))\|\approx6.4$ and the constants $k_0$, $a$,
%$b_*$ and $c_*$ of each plant, \eqref{eq:dbar} gives
%$\bar d\geq110\,\eta$, $184\,\eta$ and $135\,\eta$ for $\Sigma_1$,
%$\Sigma_2$ and $\Sigma_3$, whereas (C5) requires
%$\bar d\leq\varepsilon/8=6.3\times10^{-3}$: the condition would require
%$\eta\leq3.4\times10^{-5}$, about $60$ times smaller than the value used.

\begin{figure}[!t]
\centering
\includegraphics[width=\textwidth]{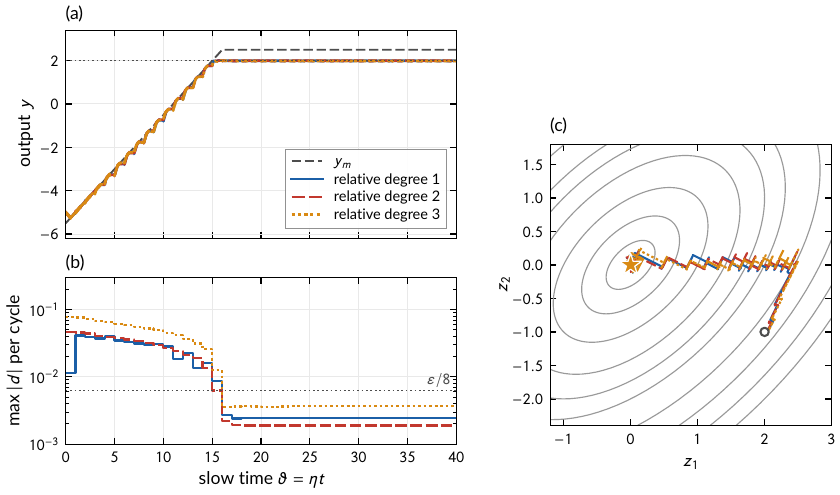}
\caption{The same controller applied to the plants $\Sigma_1$, $\Sigma_2$
and $\Sigma_3$ of \eqref{eq:plants}, of relative degree one, two and three
($\eta=2\times10^{-3}$, slow time $\vartheta=\eta t$). (a) Outputs and
reference. (b) Largest value of the perturbation $|d|=|y-\hred(v)|$ in each
search cycle; the dotted line is the level $\varepsilon/8$ of (C5). (c)
Trajectories in the $z$-plane over level curves of $h$; the circle marks
$z(0)$ and the star marks $z^*$.}
\label{fig:dynamic}
\end{figure}

Figure~\ref{fig:dynamic} shows the responses. The three outputs are
practically indistinguishable and reach $|y-y^*|\leq0.05$ at the slow times
$15.1$, $15.1$ and $15.5$, i.e., at $t\approx7.6\times10^3$ to
$7.8\times10^3$, the reduced model ($\eta\to0$) giving $15.1$; for $\vartheta\geq30$ they remain within
$2.2\times10^{-2}$, $2.1\times10^{-2}$ and $2.8\times10^{-2}$ of the
optimum, against $2.0\times10^{-2}$ for the reduced model. Panel (b) shows
the perturbation $d=y-\hred(v)$ of \eqref{eq:d}, which is what distinguishes
the three loops from the reduced one. While the output travels towards the
optimum, where the gradient is large, $|d|$ reaches $4.1\times10^{-2}$,
$4.6\times10^{-2}$ and $7.6\times10^{-2}$, above the level
$\varepsilon/8$ required by (C5); near the optimum it falls below
$3.7\times10^{-3}$, where (C5) holds. The loop thus converges although
(C5) is violated during the transient, which shows again that the
condition is sufficient but conservative. Because the search is carried
out in the coordinates $v$, the search directions in the $z$-plane are the
columns of $G$, and the trajectories zig-zag along them (panel (c)).

\begin{figure}[!t]
\centering
\includegraphics[width=\textwidth]{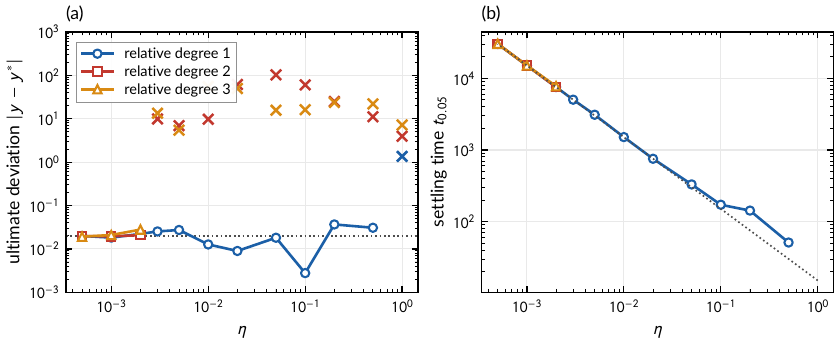}
\caption{Influence of the time-scale parameter $\eta$ for the three plants
of \eqref{eq:plants}. (a) Ultimate deviation (maximum over
$\vartheta\geq30$); crosses are runs that do not converge and the dotted
line is the value for the reduced model. (b) Physical settling time
$t_{0.05}$ of the converging runs, in plant time units; the dotted line
has slope $-1$.}
\label{fig:eta}
\end{figure}

\paragraph{Influence of $\eta$ and of the relative degree}
Figure~\ref{fig:eta} shows the ultimate deviation (maximum over
$\vartheta\geq30$) and the physical settling time for
$\eta\in[5\times10^{-4},1]$. Whenever the loop converges, the residual is
of the order of that of the reduced model ($2.0\times10^{-2}$) and the physical settling time is
inversely proportional to $\eta$, from $3.0\times10^4$ time units at
$\eta=5\times10^{-4}$ to $7.6\times10^3$ at $\eta=2\times10^{-3}$. The
admissible time-scale separation depends strongly on the relative degree:
the loop with $\Sigma_1$ converges for all the values tested up to
$\eta=0.5$, for which $t_{0.05}\approx51$ time units, and fails only for
$\eta=1$, whereas the loops with $\Sigma_2$ and $\Sigma_3$ converge for
$\eta\leq2\times10^{-3}$ and fail for $\eta\geq3\times10^{-3}$. With a
larger $\eta$, the lag introduced by the linear dynamics exceeds the time
the sliding variable takes to cross a switching band
(Remark~\ref{rem:eta}); the lower threshold of $\Sigma_2$ and $\Sigma_3$
is consistent with the larger phase lag of plants of higher relative
degree. The
bound \eqref{eq:dbar} does not reflect this difference, since it involves
only the decay rate and the norms of the plant matrices. This trade-off
between robustness to unmodeled dynamics and speed is the main limitation
of the time-scaling approach.

%=============================================================================
\section{Conclusion}
%=============================================================================

A dither-free multivariable extremum seeking controller based on a sliding mode with
a periodic switching function, an integral sliding variable and a cyclic
search was analyzed for static maps and for stable linear dynamics of unknown
order and relative degree in cascade with a map. For static maps, finite-time
entrance into an arbitrary neighborhood of the maximizer and an explicit
ultimate bound on the optimality gap were proved under the sole
requirements that the maximizer be the unique stationary point of a
smooth coercive map and that a lower bound of the gradient away from it be
known; no condition on directional derivatives is needed, and the restriction of the map
to a search direction may have several extrema. The proof is cycle-wise and
does not use averaging; it yields global results when the Hessian is
bounded and semi-global results otherwise, and an
$\mathcal{O}(\varepsilon)$ optimality gap for an appropriate scaling of the
design parameters. The integral action keeps the search active when the
reference is saturated above the optimum, which the scheme of \cite{SO:18}
does not. For dynamic maps, a consistent time-scaling of all controller
parameters, a nonsingularity condition on the steady-state gain and a
boundary-layer analysis led to practical sliding and an ultimate bound that
exhibits the joint dependence on the time-scale and switching parameters.
The simulations illustrate the predicted behavior and show the main limitation of the approach: the
time-scale separation required by the dynamic extension, which grows with the
size of the gradient in the region explored and, in the examples, with the
relative degree of the linear dynamics, slows down convergence in
physical time. For a given gain, the integral action does not speed up the
search; its benefit is the tolerance to reference saturation and the
removal of the tracking error. The sufficient conditions of the theorems
are conservative, %by factors of $30$ to $500$ in the examples,
and
they require bounds on the gradient and Hessian of the map. 
%Lemma~\ref{lem:loss} tolerates continuous bounded
%perturbations of the output of amplitude up to $\varepsilon/8$; in the
%simulations, the search withstood measurement noise of amplitude up to
%about $2\varepsilon$ with a gradual loss of accuracy, so that
%$\varepsilon$ must be at least of the order of the noise level, but
%discontinuous or stochastic noise is not covered by the analysis. No
%comparison with perturbation-based schemes was made.
Reducing the conservatism and relaxing the time-scale separation, for
instance with higher-order sliding modes or output prediction, are topics
for future research.

\bmsubsection*{Acknowledgments}
This work is dedicated to the memory of Professor \"{U}mit \"{O}zg\"{u}ner,
who passed away in January 2026, in recognition of his many inspiring
contributions to the field of automatic control, particularly his pioneering
work on sliding mode control and extremum seeking. The periodic switching
function and the cyclic search at the core of this paper trace back to his
ideas \cite{SO:21,DODA:95,SO:18}.

\bmsubsection*{Financial Disclosure}
This study was financed in part by the Coordena\c{c}\~{a}o de Aperfei\c{c}oamento de Pessoal de N\'{\i}vel Superior - Brasil (CAPES) - Finance Code 001.

\bmsubsection*{Conflicts of Interest}
The authors declare no conflicts of interest.

\bmsubsection*{Data Availability Statement}
The simulation code that generates every figure and numerical result of
Section~\ref{sec:sim} can be provided by the corresponding author under request.

\bmsubsection*{Disclosure of AI Use}
The authors' problems, ideas, and results were developed with the assistance of Claude and ChatGPT in final theorem phrasing, derivation elements in proofs, and drafting in parts of the paper, under the author's correction and complete verification.

\appendix

\bmsection{Proofs of Lemma~\ref{lem:loss} and Proposition~\ref{prop:practical}}\label{app:loss}
% (A.1), (A.2): keeps appendix equation numbers distinct from Assumptions (A1)--(A6)
\renewcommand{\theequation}{\Alph{section}.\arabic{equation}}

\begin{newtext}
Throughout, $W$ is a directional search interval with active direction $i$,
$g(t):=\partial_ih(z(t))$, and only $z_i$ moves, with $|\dot z_i|\leq\rho$.
Since $z(t)\in\K$, every point of the coordinate segment between $z(t)$ and
$z(t')$ is visited by the trajectory, and
$|g(t)-g(t')|\leq M|z_i(t)-z_i(t')|\leq M\rho|t-t'|$. By the definition of
$\bar s$,
\begin{equation}
h(z(t))-h(z(t'))=\bar s(t)-\bar s(t')+c\,(t-t').
\label{eq:app-id}
\end{equation}
Let $B_k:=[k\varepsilon-\bar d,k\varepsilon+\bar d]$ (the \emph{bands}) and
$J_k:=(k\varepsilon+\bar d,(k+1)\varepsilon-\bar d)$. If $\bar s\in J_k$, then
$\bar s+d\in(k\varepsilon,(k+1)\varepsilon)$, so $\nu=\nu_k:=(-1)^k$ and
$\dot{\bar s}=\rho g\nu_k-c$ almost everywhere; in a band, $\nu\in[-1,1]$ is
arbitrary. When $\bar d=0$, the bands reduce to the levels $k\varepsilon$.
Set $\delta:=2M\rho^2\varepsilon/c$; by \eqref{eq:lem-cond} and $c\geq\lambda$,
$\delta\leq c/8$.

\emph{Proof of Lemma~\ref{lem:loss}(a) and Proposition~\ref{prop:practical}.}
Since $\rho|g|\geq c+\beta>0$, $\sgn g$ is constant on $W$. Call $B_k$
attracting if $(-1)^k\sgn g=-1$. Then in $J_{k-1}$ (below $B_k$)
$\dot{\bar s}=\rho|g|-c\geq\beta$, and in $J_k$ (above $B_k$)
$\dot{\bar s}=-\rho|g|-c\leq-\beta$. Let $k\varepsilon$ be the highest
attracting level with $k\varepsilon-\bar d\leq\bar s(t_a)$; attracting levels
are $2\varepsilon$ apart, so $\bar s(t_a)-(k\varepsilon-\bar d)<2\varepsilon$.
If $\bar s(t_2)<k\varepsilon-\bar d$ for some $t_2$, let $t'$ be the last time
before $t_2$ with $\bar s=k\varepsilon-\bar d$; on $(t',t_2]$, $\bar s\in J_{k-1}$
(as $t_2$ may be taken close to $t'$), where $\dot{\bar s}>0$, a contradiction.
Hence $\bar s(t)-\bar s(t_a)>-2\varepsilon$ and (a) follows from
\eqref{eq:app-id}. The same argument shows that a solution in an attracting
band never leaves it. In every $J_k$, $|\dot{\bar s}|\geq\beta$ and $\bar s$
moves monotonically towards the adjacent attracting band; hence a solution
spends at most $(\varepsilon-2\bar d)/\beta$ in the $J$'s before entering a
band, and, if that band is repelling and is left, at most another
$(\varepsilon-2\bar d)/\beta$ before entering an attracting band, which it
never leaves. Outside this time set of measure at most $2\varepsilon/\beta$,
$\bar s$ lies in a band, so $\dist(s,\varepsilon\Z)\leq\dist(\bar
s,\varepsilon\Z)+|d|\leq2\bar d$. For $\bar d=0$ this is
Proposition~\ref{prop:static}(b).

\emph{Proof of Lemma~\ref{lem:loss}(b).} Fix $t\in W$ and let
$K:=\lfloor(\bar s(t_a)+\bar d)/\varepsilon\rfloor$, so that
$K\varepsilon-\bar d\leq\bar s(t_a)<(K+1)\varepsilon-\bar d$. If
$\bar s(t)\geq K\varepsilon-\bar d$, then
$\bar s(t)-\bar s(t_a)>-\varepsilon$ and \eqref{eq:app-id} gives
$h(z(t))-h(z(t_a))\geq-\varepsilon$, which implies the claim. It therefore
suffices to consider $\bar s(t)<K\varepsilon-\bar d$; then $\theta_0<t$
below exists by continuity. The subsequent last-passage times are defined
only for levels strictly above $\bar s(t)$, and if there is no complete
phase, the contributions of the initial and final pieces alone give the
estimate. For
$m=0,1,\dots$ define the last-passage times
\[
\theta_m:=\sup\{\tau\in[t_a,t]:\bar s(\tau)\geq(K-m)\varepsilon-\bar d\},
\]
for as long as the set is nonempty and $\theta_m<t$. By continuity,
$\bar s(\theta_m)=(K-m)\varepsilon-\bar d$, $\bar s<(K-m)\varepsilon-\bar d$
on $(\theta_m,t]$, and $\theta_0\leq\theta_1\leq\cdots$. Let $N$ be the
number of complete \emph{phases} $[\theta_m,\theta_{m+1}]$. By
\eqref{eq:app-id}, the initial piece $[t_a,\theta_0]$ and the final piece
$[\theta_N,t]$ each contribute at least $-\varepsilon$ to $h(z(t))-h(z(t_a))$,
because $\bar s$ decreases by at most $\varepsilon$ on them, and each phase
contributes $-\varepsilon+c(\theta_{m+1}-\theta_m)\geq-\varepsilon$.

\emph{Structure of a phase.} In phase $m$, let $\beta_m$ be the first time
after $\theta_m$ at which $\bar s=(K-m-1)\varepsilon+\bar d$ (it exists,
since $\bar s(\theta_{m+1})$ is below this value). On $(\theta_m,\beta_m)$,
$\bar s\in J_{K-m-1}$, so $\nu=\nu_{K-m-1}$, and $\bar s$ decreases by
exactly $\varepsilon-2\bar d$; hence
\begin{equation}
T_m^J:=\beta_m-\theta_m=\frac{\varepsilon-2\bar d}{c-x_m},\qquad
x_m:=\rho\,\nu_{K-m-1}\,\bar g_m,
\label{eq:app-T}
\end{equation}
where $\bar g_m$ is the average of $g$ over $(\theta_m,\beta_m)$; in
particular $c-x_m>0$. Moreover, $\rho g(\beta_m)\nu_{K-m-1}\leq c$, since
otherwise $\dot{\bar s}>0$ just before $\beta_m$; and
$\rho g(\theta_{m+1})\nu_{K-m-2}\leq c$, since otherwise $\bar s$ would
return above $(K-m-1)\varepsilon-\bar d$ after $\theta_{m+1}$. Consecutive
phases have opposite signs, $\nu_{K-m-2}=-\nu_{K-m-1}$.

\emph{Pairs of phases.} Group the phases into consecutive pairs
$(m,m+1)$, with at most one phase left over. For a pair with duration
$T:=\theta_{m+2}-\theta_m$, \eqref{eq:app-id} gives
\[
\Delta h:=h(z(\theta_{m+2}))-h(z(\theta_m))=-2\varepsilon+cT .
\]
If $T\geq2\varepsilon/c$, then $\Delta h\geq0$. Otherwise the pair is
called \emph{short}. In a short pair, all visited points lie on a
segment of length at most $2\rho\varepsilon/c$, so, with $\nu:=\nu_{K-m-1}$,
$x_1:=\rho\nu\bar g_m$ and $x_2:=\rho\nu\bar g_{m+1}$,
\[
|x_1-x_2|\leq\rho M\cdot\frac{2\rho\varepsilon}{c}=\delta .
\]
From $T_m^J,T_{m+1}^J<2\varepsilon/c$ and \eqref{eq:app-T} (with
$c-x_{m+1}=c+x_2$) and $\bar d\leq\varepsilon/8$,
$c-x_1>3c/8$ and $c+x_2>3c/8$; hence $c+x_1>3c/8-\delta\geq c/4$. Using
$T\geq T_m^J+T_{m+1}^J$,
\[
\Delta h\geq-2\varepsilon+(\varepsilon-2\bar d)\Big(\frac{c}{c-x_1}+\frac{c}{c+x_2}\Big)
=-4\bar d+(\varepsilon-2\bar d)\,F,\qquad
F:=\frac{x_1}{c-x_1}-\frac{x_2}{c+x_2}.
\]
Since $|x_1|<c$, $F(x_1,x_1)=2x_1^2/(c^2-x_1^2)\geq0$, and the derivative of
$x\mapsto x/(c+x)$ is $c/(c+x)^2\leq16/c$ between $x_1$ and $x_2$ (where
$c+x\geq c/4$). Hence $F\geq-16\delta/c$, and
\[
\Delta h\geq-4\bar d-\frac{16\varepsilon\delta}{c}
=-4\bar d-\frac{32M\rho^2\varepsilon^2}{c^2}\geq-\mu .
\]

\emph{Counting short pairs.} In a short pair, the two inequalities obtained in
the structure of a phase at the times $\beta_m$ and $\theta_{m+1}$, which are
less than $2\varepsilon/c$ apart, give $\rho|g(\beta_m)|\leq c+\delta$, and
therefore $\rho|g|\leq c+2\delta\leq5c/4$ during the whole pair. Then
$|\dot{\bar s}|\leq\rho|g|+c\leq9c/4$ on the $J$-parts, so each
$T^J\geq(\varepsilon-2\bar d)\,4/(9c)\geq\varepsilon/(3c)$, and a short pair lasts at
least $2\varepsilon/(3c)$. Short pairs are disjoint, so their number in
$[t_a,t]$ is at most $3c(t-t_a)/(2\varepsilon)+1\leq3(p+\lambda)(t-t_a)/(2\varepsilon)+1$.

\emph{Final step.} Adding the contributions of the initial and final pieces
($\geq-2\varepsilon$), of the leftover phase ($\geq-\varepsilon$), of the
non-short pairs ($\geq0$) and of the short pairs (each $\geq-\mu$),
\[
h(z(t))-h(z(t_a))\geq-3\varepsilon-\mu\Big(1+\frac{3(p+\lambda)(t-t_a)}{2\varepsilon}\Big)
\geq-\ell(\varepsilon,\bar d,t-t_a).
\]
\end{newtext}


\begin{thebibliography}{51}
\providecommand{\natexlab}[1]{#1}
\providecommand{\url}[1]{\texttt{#1}}
\expandafter\ifx\csname urlstyle\endcsname\relax
  \providecommand{\doi}[1]{doi: #1}\else
  \providecommand{\doi}{doi: \begingroup \urlstyle{rm}\Url}\fi

\bibitem[\protect\citeauthoryear{Ariyur and Krsti\'{c}}{Ariyur and
  Krsti\'{c}}{}]{AK:03}
K.~B. Ariyur, and M.~Krsti\'{c}. 2003.
\newblock {\it Real-Time Optimization by Extremum-Seeking Control}.
\newblock Hoboken, NJ: John Wiley \& Sons.

\bibitem[\protect\citeauthoryear{Tan, Moase, Manzie, Ne\v{s}i\'{c}, and
  Mareels}{Tan et~al.}{}]{NMMM:10}
Y.~Tan, W.~H. Moase, C.~Manzie, D.~Ne\v{s}i\'{c},, and I.~M.~Y. Mareels. 2010.
\newblock ``Extremum seeking from 1922 to 2010.''   In {\it Proceedings of the
  29th Chinese Control Conference (CCC)},   14--26.
\newblock Beijing, China.

\bibitem[\protect\citeauthoryear{Oliveira and Krsti\'{c}}{Oliveira and
  Krsti\'{c}}{}]{OK:22}
T.~R. Oliveira, and M.~Krsti\'{c}. 2022.
\newblock {\it Extremum Seeking through Delays and {PDE}s}.
\newblock Philadelphia: SIAM.

\bibitem[\protect\citeauthoryear{Paz, Oliveira, Pino, and Fontana}{Paz
  et~al.}{}]{POPF2020}
P.~Paz, T.~R. Oliveira, A.~V. Pino,, and A.~P. Fontana.
\newblock ``Model-free neuromuscular electrical stimulation by stochastic
  extremum seeking.''  .
\newblock {\it IEEE Transactions on Control Systems Technology\/}~28, no. 1
  (2020): 238--253.

\bibitem[\protect\citeauthoryear{Oliveira, Rodrigues, Krsti\'{c}, and
  Ba\c{s}ar}{Oliveira et~al.}{}]{ORKBEK:19}
T.~R. Oliveira, V.~H.~P. Rodrigues, M.~Krsti\'{c},, and T.~Ba\c{s}ar.
\newblock ``Nash equilibrium seeking in quadratic noncooperative games under
  two delayed information-sharing schemes.''  .
\newblock {\it Journal of Optimization Theory and Applications\/}~191 (2021):
  700--735.

\bibitem[\protect\citeauthoryear{Oliveira, Rodrigues, Krsti\'{c}, and
  Ba\c{s}ar}{Oliveira et~al.}{}]{Basar_heat}
T.~R. Oliveira, V.~H.~P. Rodrigues, M.~Krsti\'{c},, and T.~Ba\c{s}ar.
  2021{\natexlab{b}}.
\newblock ``Nash equilibrium seeking with players acting through heat {PDE}
  dynamics.''   In {\it Proceedings of the American Control Conference (ACC)},
   684--689.

\bibitem[\protect\citeauthoryear{Oliveira, Rodrigues, Krsti\'{c}, and
  Ba\c{s}ar}{Oliveira et~al.}{}]{Basar_heterogeneous}
T.~R. Oliveira, V.~H.~P. Rodrigues, M.~Krsti\'{c},, and T.~Ba\c{s}ar.
  2021{\natexlab{c}}.
\newblock ``Nash equilibrium seeking in heterogeneous noncooperative games with
  players acting through heat {PDE} dynamics and delays.''   In {\it
  Proceedings of the 60th IEEE Conference on Decision and Control (CDC)},
  1167--1173.

\bibitem[\protect\citeauthoryear{Salamah and \"{O}zg\"{u}ner}{Salamah and
  \"{O}zg\"{u}ner}{}]{SO:21}
Y.~Bin Salamah, and {\"{U}}.~\"{O}zg\"{u}ner.
\newblock ``Distributed extremum-seeking for wind farm power maximization using
  sliding mode control.''  .
\newblock {\it Energies\/}~14, no. 4 (2021): 828.

\bibitem[\protect\citeauthoryear{Pessoa, Mendes, Oliveira, Oliveira-Esquerre,
  and Krsti\'{c}}{Pessoa et~al.}{}]{RPFT:19}
R.~W.~S. Pessoa, F.~Mendes, T.~R. Oliveira, K.~Oliveira-Esquerre,, and
  M.~Krsti\'{c}.
\newblock ``Numerical optimization based on generalized extremum seeking for
  fast methane production by a modified {ADM1}.''  .
\newblock {\it Journal of Process Control\/}~84 (2019): 56--69.

\bibitem[\protect\citeauthoryear{Oliveira, Feiling, Koga, and
  Krsti\'{c}}{Oliveira et~al.}{}]{OFKK2020}
T.~R. Oliveira, J.~Feiling, S.~Koga,, and M.~Krsti\'{c}.
\newblock ``Extremum seeking for unknown scalar maps in cascade with a class of
  parabolic partial differential equations.''  .
\newblock {\it International Journal of Adaptive Control and Signal
  Processing\/}~35, no. 7 (2021): 1162--1187.

\bibitem[\protect\citeauthoryear{Yu, Koga, Oliveira, and Krsti\'{c}}{Yu
  et~al.}{}]{YSOK:2020}
H.~Yu, S.~Koga, T.~R. Oliveira,, and M.~Krsti\'{c}.
\newblock ``Extremum seeking for traffic congestion control with a downstream
  bottleneck.''  .
\newblock {\it Journal of Dynamic Systems, Measurement, and Control\/}~143, no.
  3 (2021): 031007.

\bibitem[\protect\citeauthoryear{Oliveira, Poveda, and Guay}{Oliveira
  et~al.}{}]{OPG:26}
T.~R. Oliveira, J.~I. Poveda,, and M.~Guay.
\newblock ``Into the second century of extremum seeking control: An
  introduction to the special issue.''  .
\newblock {\it IEEE Control Systems\/}~46, no. 2 (2026): 36--38.

\bibitem[\protect\citeauthoryear{Oliveira, Krsti\'{c}, and Ba\c{s}ar}{Oliveira
  et~al.}{}]{OKB:26}
T.~R. Oliveira, M.~Krsti\'{c},, and T.~Ba\c{s}ar.
\newblock ``Extremum and {N}ash equilibrium seeking with delays and {PDE}s:
  Designs \& applications into the second century of extremum-seeking
  control.''  .
\newblock {\it IEEE Control Systems\/}~46, no. 2 (2026): 39--87.

\bibitem[\protect\citeauthoryear{Ghaffari, Krsti\'{c}, and
  Ne\v{s}i\'{c}}{Ghaffari et~al.}{}]{GKN:12}
A.~Ghaffari, M.~Krsti\'{c},, and D.~Ne\v{s}i\'{c}.
\newblock ``Multivariable {N}ewton-based extremum seeking.''  .
\newblock {\it Automatica\/}~48, no. 8 (2012): 1759--1767.

\bibitem[\protect\citeauthoryear{Xiao, Li, and Seem}{Xiao et~al.}{}]{XLS:14}
Y.~Xiao, Y.~Li,, and J.~E. Seem. 2014.
\newblock ``Multi-variable extremum seeking control for mini-split
  air-conditioning system.''   In {\it Proceedings of the International
  Refrigeration and Air Conditioning Conference}, Purdue University, West
  Lafayette, IN.
\newblock Paper 2508.

\bibitem[\protect\citeauthoryear{Toloue and Moallem}{Toloue and
  Moallem}{}]{TM:17}
S.~F. Toloue, and M.~Moallem.
\newblock ``Multivariable sliding-mode extremum seeking control with
  application to alternator maximum power point tracking.''  .
\newblock {\it IEEE Transactions on Industrial Electronics\/}~64, no. 8 (2017):
  6383--6391.

\bibitem[\protect\citeauthoryear{Peixoto, Oliveira, Dias, and Monteiro}{Peixoto
  et~al.}{}]{PODM:20}
A.~J. Peixoto, T.~R. Oliveira, D.~P. Dias,, and J.~C. Monteiro.
\newblock ``Multivariable extremum-seeking by periodic switching functions with
  application to {R}aman optical amplifiers.''  .
\newblock {\it Control Engineering Practice\/}~96 (2020): 104278.

\bibitem[\protect\citeauthoryear{Tan, Ne\v{s}i\'{c}, and Mareels}{Tan
  et~al.}{}]{TNM:06}
Y.~Tan, D.~Ne\v{s}i\'{c},, and I.~M.~Y. Mareels.
\newblock ``On non-local stability properties of extremum seeking control.''  .
\newblock {\it Automatica\/}~42, no. 6 (2006): 889--903.

\bibitem[\protect\citeauthoryear{Oliveira, Krsti\'{c}, and Tsubakino}{Oliveira
  et~al.}{}]{OKT:17}
T.~R. Oliveira, M.~Krsti\'{c},, and D.~Tsubakino.
\newblock ``Extremum seeking for static maps with delays.''  .
\newblock {\it IEEE Transactions on Automatic Control\/}~62, no. 4 (2017):
  1911--1926.

\bibitem[\protect\citeauthoryear{Oliveira and Krsti\'{c}}{Oliveira and
  Krsti\'{c}}{}]{OK:23}
T.~R. Oliveira, and M.~Krsti\'{c}.
\newblock ``Extremum seeking for infinite-dimensional systems.''  .
\newblock {\it Annual Reviews in Control\/}~56 (2023): 100908.

\bibitem[\protect\citeauthoryear{Zhu, Fridman, and Oliveira}{Zhu
  et~al.}{}]{Emilia_TAC}
Y.~Zhu, E.~Fridman,, and T.~R. Oliveira.
\newblock ``Sampled-data extremum seeking with constant delay: a time-delay
  approach.''  .
\newblock {\it IEEE Transactions on Automatic Control\/}~68 (2023): 432--439.

\bibitem[\protect\citeauthoryear{Rusiti, Evangelisti, Oliveira, Gerdts, and
  Krsti\'{c}}{Rusiti et~al.}{}]{Damir_LCSS}
D.~Rusiti, G.~Evangelisti, T.~R. Oliveira, M.~Gerdts,, and M.~Krsti\'{c}.
\newblock ``Stochastic extremum seeking for dynamic maps with delays.''  .
\newblock {\it IEEE Control Systems Letters\/}~3 (2019): 61--66.

\bibitem[\protect\citeauthoryear{Oliveira and Krsti\'{c}}{Oliveira and
  Krsti\'{c}}{}]{Newton_TDS}
T.~R. Oliveira, and M.~Krsti\'{c}.
\newblock ``{N}ewton-based extremum seeking under actuator and sensor delays.''
   .
\newblock {\it IFAC-PapersOnLine\/}~48 (2015): 304--309.

\bibitem[\protect\citeauthoryear{Rusiti, Oliveira, Krsti\'{c}, and
  Gerdts}{Rusiti et~al.}{}]{Damir_EJC}
D.~Rusiti, T.~R. Oliveira, M.~Krsti\'{c},, and M.~Gerdts.
\newblock ``Robustness to delay mismatch in extremum seeking.''  .
\newblock {\it European Journal of Control\/}~62 (2021): 75--83.

\bibitem[\protect\citeauthoryear{Oliveira and Krsti\'{c}}{Oliveira and
  Krsti\'{c}}{}]{PDE_cascades_SCL}
T.~R. Oliveira, and M.~Krsti\'{c}.
\newblock ``Extremum seeking boundary control for {PDE}--{PDE} cascades.''  .
\newblock {\it Systems \& Control Letters\/}~155 (2021): 105004.

\bibitem[\protect\citeauthoryear{Oliveira, Feiling, and Krsti\'{c}}{Oliveira
  et~al.}{}]{RAD_PDE_ALCOS}
T.~R. Oliveira, J.~Feiling,, and M.~Krsti\'{c}.
\newblock ``Extremum seeking for maximizing higher derivatives of unknown maps
  in cascade with reaction-advection-diffusion {PDE}s.''  .
\newblock {\it IFAC-PapersOnLine\/}~52 (2019): 210--215.

\bibitem[\protect\citeauthoryear{Rodrigues, Oliveira, Hsu, Diagne, and
  Krsti\'{c}}{Rodrigues et~al.}{}]{RODK:25}
V.~H.~P. Rodrigues, T.~R. Oliveira, L.~Hsu, M.~Diagne,, and M.~Krsti\'{c}.
\newblock ``Event-triggered and periodic event-triggered extremum seeking
  control.''  .
\newblock {\it Automatica\/}~174 (2025): 112161.

\bibitem[\protect\citeauthoryear{Luo, Rodrigues, Oliveira, and Krsti\'{c}}{Luo
  et~al.}{}]{LROK:26}
R.~Luo, V.~H.~P. Rodrigues, T.~R. Oliveira,, and M.~Krsti\'{c}.
\newblock ``Gradient- and {N}ewton-based unit vector extremum seeking
  control.''  .
\newblock {\it International Journal of Robust and Nonlinear Control\/} (2026):
  1--18.
\newblock Early View, doi:10.1002/rnc.70678.

\bibitem[\protect\citeauthoryear{Scheinker}{Scheinker}{}]{S:17}
A.~Scheinker.
\newblock ``Bounded extremum seeking for angular velocity actuated control of
  nonholonomic unicycle.''  .
\newblock {\it Optimal Control Applications and Methods\/}~38, no. 4 (2017):
  575--585.

\bibitem[\protect\citeauthoryear{Qiao, Cai, Gao, Sun, and Dai}{Qiao
  et~al.}{}]{QCGSD:25}
J.~Qiao, X.~Cai, B.~Gao, M.~Sun,, and M.~Dai.
\newblock ``Distributed extremum seeking for constrained convex optimization
  with input dead-zone.''  .
\newblock {\it Optimal Control Applications and Methods\/}~46, no. 6 (2025):
  2987--3001.

\bibitem[\protect\citeauthoryear{Kashani, Panahi, Chakrabarty, and
  Danielson}{Kashani et~al.}{}]{KPCD:24}
A.~Kashani, S.~Panahi, A.~Chakrabarty,, and C.~Danielson.
\newblock ``Robust data-driven dynamic optimization using a set-based gradient
  estimator.''  .
\newblock {\it Optimal Control Applications and Methods\/}~45, no. 5 (2024):
  2325--2345.

\bibitem[\protect\citeauthoryear{Oliveira, Fridman, and Hsu}{Oliveira
  et~al.}{}]{OFH:23}
T.~R. Oliveira, L.~Fridman,, and L.~Hsu. (Eds.) 2023.
\newblock {\it Sliding-Mode Control and Variable-Structure Systems: The State
  of the Art}, edited by T.~R. Oliveira, L.~Fridman, and L.~HsuVol 490 of {\it
  Studies in Systems, Decision and Control}.
\newblock Cham: Springer International Publishing.

\bibitem[\protect\citeauthoryear{Nunes, Peixoto, Oliveira, and Hsu}{Nunes
  et~al.}{}]{NPOH:14}
E.~V.~L. Nunes, A.~J. Peixoto, T.~R. Oliveira,, and L.~Hsu.
\newblock ``Global exact tracking for uncertain {MIMO} linear systems by output
  feedback sliding mode control.''  .
\newblock {\it Journal of the Franklin Institute\/}~351, no. 4 (2014):
  2015--2032.

\bibitem[\protect\citeauthoryear{Oliveira, Hsu, and Nunes}{Oliveira
  et~al.}{}]{OHN:22}
T.~R. Oliveira, L.~Hsu,, and E.~V.~L. Nunes.
\newblock ``Smooth sliding control to overcome chattering arising in classical
  {SMC} and super-twisting algorithm in the presence of unmodeled dynamics.''
  .
\newblock {\it Journal of the Franklin Institute\/}~359, no. 2 (2022):
  1235--1256.

\bibitem[\protect\citeauthoryear{Korovin and Utkin}{Korovin and
  Utkin}{}]{KU:74}
S.~K. Korovin, and V.~I. Utkin.
\newblock ``Using sliding modes in static optimization and nonlinear
  programming.''  .
\newblock {\it Automatica\/}~10, no. 5 (1974): 525--532.

\bibitem[\protect\citeauthoryear{Oliveira, Hsu, and Peixoto}{Oliveira
  et~al.}{}]{OHP:11}
T.~R. Oliveira, L.~Hsu,, and A.~J. Peixoto.
\newblock ``Output-feedback global tracking for unknown control direction
  plants with application to extremum-seeking control.''  .
\newblock {\it Automatica\/}~47, no. 9 (2011): 2029--2038.

\bibitem[\protect\citeauthoryear{Oliveira, Peixoto, and Hsu}{Oliveira
  et~al.}{}]{OPH:11}
T.~R. Oliveira, A.~J. Peixoto,, and L.~Hsu.
\newblock ``Global real-time optimization by output-feedback extremum-seeking
  control with sliding modes.''  .
\newblock {\it Journal of the Franklin Institute\/}~349, no. 4 (2012):
  1397--1415.

\bibitem[\protect\citeauthoryear{Teixeira and {\.{Z}}ak}{Teixeira and
  {\.{Z}}ak}{}]{TZ:98}
M.~C.~M. Teixeira, and S.~H. {\.{Z}}ak.
\newblock ``Analog neural nonderivative optimizers.''  .
\newblock {\it IEEE Transactions on Neural Networks\/}~9, no. 4 (1998):
  629--638.

\bibitem[\protect\citeauthoryear{Drakunov, \"{O}zg\"{u}ner, Dix, and
  Ashrafi}{Drakunov et~al.}{}]{DODA:95}
S.~Drakunov, {\"{U}}.~\"{O}zg\"{u}ner, P.~Dix,, and B.~Ashrafi.
\newblock ``{ABS} control using optimum search via sliding modes.''  .
\newblock {\it IEEE Transactions on Control Systems Technology\/}~3, no. 1
  (1995): 79--85.

\bibitem[\protect\citeauthoryear{Salamah and \"{O}zg\"{u}ner}{Salamah and
  \"{O}zg\"{u}ner}{}]{SO:18}
Y.~Bin Salamah, and {\"{U}}.~\"{O}zg\"{u}ner. 2018.
\newblock ``Sliding mode multivariable extremum seeking control with
  application to wind farm power optimization.''   In {\it Proceedings of the
  American Control Conference (ACC)},   5321--5326.

\bibitem[\protect\citeauthoryear{Aminde, Oliveira, and Hsu}{Aminde
  et~al.}{}]{AOH:20}
N.~O. Aminde, T.~R. Oliveira,, and L.~Hsu.
\newblock ``Multivariable extremum seeking control via cyclic search and
  monitoring function.''  .
\newblock {\it International Journal of Adaptive Control and Signal
  Processing\/}~35 (2021): 1217--1232.

\bibitem[\protect\citeauthoryear{Aminde, Oliveira, and Hsu}{Aminde
  et~al.}{}]{AOH:25}
N.~O. Aminde, T.~R. Oliveira,, and L.~Hsu.
\newblock ``Global output-feedback extremum seeking control with source seeking
  experiments.''  .
\newblock {\it International Journal of Robust and Nonlinear Control\/}~35, no.
  12 (2025): 5156--5171.

\bibitem[\protect\citeauthoryear{Aminde, Oliveira, and Hsu}{Aminde
  et~al.}{}]{AOH:22}
N.~O. Aminde, T.~R. Oliveira,, and L.~Hsu. 2022.
\newblock ``Multivariable sliding mode-based extremum seeking control via
  periodic switching function and cyclic search.''   In {\it Proceedings of the
  16th International Workshop on Variable Structure Systems (VSS)},   202--207.

\bibitem[\protect\citeauthoryear{Aminde, Oliveira, and Hsu}{Aminde
  et~al.}{}]{AOH:24}
N.~O. Aminde, T.~R. Oliveira,, and L.~Hsu. 2024.
\newblock ``Multivariable extremum seeking control for dynamic maps through
  sliding modes and periodic switching function.''   In {\it Proceedings of the
  17th International Workshop on Variable Structure Systems (VSS)},   113--118.

\bibitem[\protect\citeauthoryear{Filippov}{Filippov}{}]{Filippov:88}
A.~F. Filippov 1988.
\newblock {\it Differential Equations with Discontinuous Righthand Sides}.
\newblock Dordrecht: Kluwer Academic Publishers.

\bibitem[\protect\citeauthoryear{Utkin, Guldner, and Shi}{Utkin
  et~al.}{}]{Uetal:99}
V.~Utkin, J.~Guldner,, and J.~Shi. 1999.
\newblock {\it Sliding Mode Control in Electromechanical Systems}.
\newblock London: Taylor \& Francis.

\bibitem[\protect\citeauthoryear{Levant}{Levant}{}]{L:03}
A.~Levant.
\newblock ``Higher-order sliding modes, differentiation and output-feedback
  control.''  .
\newblock {\it International Journal of Control\/}~76, no. 9--10 (2003):
  924--941.

\bibitem[\protect\citeauthoryear{Kokotovi\'{c}, Khalil, and
  O'Reilly}{Kokotovi\'{c} et~al.}{}]{KKO:1999}
P.~Kokotovi\'{c}, H.~K. Khalil,, and J.~O'Reilly. 1999.
\newblock {\it Singular Perturbation Methods in Control: Analysis and Design}.
\newblock Philadelphia: SIAM.

\bibitem[\protect\citeauthoryear{Oliveira, Costa, Catunda, Pino, Barbosa, and
  de~Souza}{Oliveira et~al.}{}]{MED_2017}
T.~R. Oliveira, L.~R. Costa, J.~M.~Y. Catunda, A.~V. Pino, W.~Barbosa,, and
  M.~N. de~Souza.
\newblock ``Time-scaling based sliding mode control for neuromuscular
  electrical stimulation under uncertain relative degrees.''  .
\newblock {\it Medical Engineering \& Physics\/}~44 (2017): 53--62.

\bibitem[\protect\citeauthoryear{Aminde, Oliveira, and Hsu}{Aminde
  et~al.}{}]{AOH:14}
N.~O. Aminde, T.~R. Oliveira,, and L.~Hsu. 2014.
\newblock ``Monitoring function based extremum seeking control for uncertain
  relative degrees with light source seeking experiments.''   In {\it
  Proceedings of the 53rd IEEE Conference on Decision and Control (CDC)},
  3456--3462.

\bibitem[\protect\citeauthoryear{Rosenbrock}{Rosenbrock}{}]{R:60}
H.~H. Rosenbrock.
\newblock ``An automatic method for finding the greatest or least value of a
  function.''  .
\newblock {\it The Computer Journal\/}~3, no. 3 (1960): 175--184.

\end{thebibliography}
\end{document}